\documentclass[11pt,a4paper]{amsart}
\usepackage[hmargin=3.3cm, vmargin={4cm, 4cm}]{geometry}
\usepackage{amssymb,amsthm,mathtools,enumitem,csquotes,xcolor,mathrsfs}
\usepackage{myamsabstract}
\usepackage[initials,msc-links,nobysame]{amsrefs} 
\usepackage[english]{babel}
\usepackage[final,tracking=true,kerning=true,spacing=true,
factor=1000,stretch=20,shrink=20,babel=true]{microtype}
\microtypecontext{spacing=nonfrench}
\usepackage{hyperref}

\mathtoolsset{showonlyrefs}
\definecolor{refblue}{HTML}{1002f5}
\definecolor{refgreen}{HTML}{019100}
\hypersetup{colorlinks, 
linkcolor={refgreen}, 
citecolor={refgreen}, 
urlcolor={black}}
\setlist{topsep=6pt, itemsep=0.4em, after=\vspace{2pt}}
\numberwithin{equation}{section}
\newtheorem{thm}{Theorem}[section]
\newtheorem{cor}[thm]{Corollary}
\newtheorem{lem}[thm]{Lemma}
\newtheorem{prop}[thm]{Proposition}
\newtheorem{claim}[thm]{Claim}

\theoremstyle{definition}

\theoremstyle{remark}
\newtheorem{rem}[thm]{Remark}
\newtheorem{example}[thm]{Example}

\newcommand{\C}{\mathbb{C}}
\newcommand{\D}{\mathbb{D}}
\newcommand{\R}{\mathbb{R}}
\newcommand{\N}{\mathbb{N}}
\newcommand{\T}{\mathbb{T}}
\newcommand{\Z}{\mathbb{Z}}
\DeclareMathOperator{\im}{Im}
\newcommand{\bigO}{\mathcal{O}}
\newcommand{\calS}{\mathcal{S}}

\renewcommand{\Re}{\operatorname{Re}}
\renewcommand{\Im}{\operatorname{Im}}
\newcommand{\re}{\operatorname{Re}}

\begin{document}                   

\subjclass[2020]{60B20, 30E15, 41A10, 47B32} 
\keywords{Orthogonal polynomials, Fock spaces, resolution of identity}

\title[Resolutions of identity and orthogonal polynomials]
{Approximate resolutions of identity and orthogonal polynomials
in weighted Fock spaces}

\author{Dario Giandinoto \and Aron Wennman} 

\begin{abstract}
In this paper we develop an approach to asymptotics of planar
orthogonal polynomials based on a stable uniqueness property of resolutions of identity
in Fock-type spaces. This reduces the task of constructing an approximate orthonormal 
basis to the inversion of a certain nonlinear oscillatory integral, which can
be approached with tools from analytic microlocal analysis. 
As an illustration of the method, we give an explicit asymptotic formula for the leading 
coefficients of planar orthogonal polynomials with respect to so-called Hele--Shaw weights,
including the term of order \(1/N\).
\end{abstract}
\newgeometry{hmargin=3.3cm, vmargin={3cm, 3.2cm}}
\maketitle

\section{Introduction} 
\label{s:intro} 
\subsection{Overview} Denote by \(\mathrm{Pol}_M(\C)\) the space of analytic 
polynomials of degree at most \(M\) and by \(dA\) 
the standard area element on the complex plane \(\C\) normalized 
so that the unit disk has unit area.
Fix a real-analytic real-valued function \(Q\) (the \emph{potential}),
subject to the growth condition
\begin{equation}
\label{eq:growth}
\liminf_{|z|\to+\infty}\frac{Q(z)}{\log|z|^2}=+\infty.
\end{equation}
We will be interested in the sequence \(\{P_{n,N}\}_{k\ge 0}\) of 
orthonormal polynomials in the polynomial Fock-type spaces
\[
A^2_M\big(\C,e^{-NQ}dA\big):=\mathrm{Pol}_M(\C)\cap L^2\big(\C,e^{-NQ}dA\big),
\]
endowed with the standard \(L^2\)-inner product 
\(\langle \cdot,\cdot\rangle_N=\langle \cdot,\cdot\rangle_{L^2(\C,e^{-NQ}dA)}\). 
Motivated by applications to non-Hermitian random matrix theory, 
there has recently been substantial interest in understanding 
the asymptotic behavior of these polynomials, 
see in particular \cites{HedenmalmWennmanActa, HedenmalmCPAM}. To
describe the known results, we let \(\tau=n/N\)
and denote by \(\mu_\tau\) be the weighted equilibrium measure of mass 
\(\tau\) in the external field \(Q\). If its support \(\mathcal{S}_\tau\) 
is bounded by a regular Jordan curve for \(\tau\) in some interval 
\([\tau_0-\epsilon,\tau_0+\epsilon]\), then
\begin{equation}
\label{eq:OP-asymp-full}
P_{n,N}(z)=N^{\frac14}\big(\phi'_\tau(z)\big)^{\frac12}\phi_\tau^n(z) \,e^{\frac{N}{2}\mathcal{Q}_\tau(z)}
\Big(\sum_{j=0}^\kappa N^{-j}\mathcal{B}_{j,\tau}(z) + O\big(N^{-{k_0}-1}\big)\Big)
\end{equation}
as \(n=\tau N\to\infty\) with \([\tau_0-\frac{\epsilon}2,\tau_0+\frac{\epsilon}2]\), 
and the error term is uniform in \(\tau\) provided that 
\(d(z,\mathcal{S}_\tau^c)\le C N^{-1/2}\log N\). 
Here, \(\phi_\tau\) is the exterior conformal mapping, \(\mathcal{Q}_\tau\) 
is the so-called Szeg\H{o} function associated to \(Q\) and the curve 
\(\partial\mathcal{S}_\tau\), 
and \(\mathcal{B}_{j\tau}\) are certain bounded 
analytic functions whose precise definitions will appear below.
By performing a finer analysis of
the corrections \(\mathcal{B}_{j,\tau}\) and letting the number \(\kappa\) 
of correction terms depend on \(N\), 
the error term was improved to order \(\bigO(e^{-\varepsilon\sqrt{n}})\)
in \cite{HedenmalmCPAM} (see also \cite{HedenmalmWennmanTAMS}).

The original approach in \cites{HedenmalmWennmanActa} 
was based on \enquote{foliating} the planar orthogonality into orthogonality relations 
along a family of Jordan curves, which are much easier to analyze. 
The later approach of Hedenmalm is instead based on characterization of orthogonality through a \(\bar\partial\)-problem 
due to Its--Takhtajan \cite{ItsTakhtajan}, termed a \emph{soft Riemann Hilbert problem} in \cite{HedenmalmCPAM}
due to its reminiscence of the Riemann--Hilbert problem characterization of 
orthogonal polynomials on the real line.
While these methods both yield detailed asymptotic information, it has remained open
what are the optimal error terms in  \eqref{eq:OP-asymp-full}, whether the expansion
remains valid on a fixed neighborhood of the droplet boundary,
and hence whether the zeros of the orthogonal polynomials may approach the
boundary \(\partial\mathcal{S}_\tau\) as the degree \(n=\tau N\) grows. The recent manuscript \cite{HedenmalmAddendum}, which was prompted in part by intution from the present work, appears to resolve these issues. 
 
In this paper, we propose a new method to derive asymptotics of the orthogonal polynomials in
\(A_n(\C,e^{-nQ}dA)\), which is closer in spirit to the microlocal 
approach to Bergman kernel asymptotics. In that context, analogous problems concerning the 
nature of divergent asymptotic expansions were settled recently.
The basis for our approach is a quantitative uniqueness 
result for the reproducing kernel of \(A^2_M(\C,e^{-NQ}dA)\), outlined in the next section. 
Roughly speaking it asserts that if \(\{q_{n,N}\}_{n\le M}\) is a sequence
of polynomials ordered by increasing degree such that
\begin{equation}
\label{eq:kernel-L}
L_{M,N}(z,w)\overset{\rm def}{=}
\sum_{n= 0}^Mq_{n,N}(z)\overline{q_{n,N}(w)}e^{-\frac{N}{2}(Q(z)+Q(w))}
\end{equation}
is close to the true reproducing kernel 
\begin{equation}
K_{M,N}(z,w)=\sum_{n= 0}^M P_{n,N}(z)\overline{P_{n,N}(w)}e^{-\frac{N}{2}(Q(z)+Q(w))}
\end{equation}
on a neighborhood \(\mathcal{N}\) 
of a given curve \(\partial\mathcal{S}_\tau\), 
then \(q_{n,N}\) is a good approximation of \(P_{n,N}\)
for large \(n=\tau N\).
The precise result is formulated in Theorem~\ref{thm:stability} below.

We look for candidate basis functions \(q_{n,N}\) 
of the form \(N^{1/4}e^{v_{\tau,N}}\phi_\tau^n(z)e^{N\mathcal{Q}_\tau/2}\) 
where \(v_{\tau,N}(z)\) are bounded holomorphic functions
with asymptotic expansions
\begin{equation}
\label{eq:asymp-u}
v_{\tau,N}\sim \sum_{j\ge 0} N^{-j}\widehat{v}_{j,\tau}(z).
\end{equation}
Informally speaking, the goal is to choose the coefficients \(\widehat{v}_{j,\tau}\) 
so that \(L_{M,N}(z,w)\) approximates \(K_{M,N}(z,w)\)
sufficiently well. We reduce this problem to showing that 
\[
\int e^{v_{\tau,N}(z) + \overline{v_{\tau,N}(w)}} e^{N( V_\tau(z,w) - \frac{1}{2}(Q(z) + Q(w)))}
d\tau\sim K_{M,N}(z,w)
\]
for \((z,w)\) close to the diagonal of \(\mathcal{N}\times\mathcal{N}\), where
\[
V_\tau(z,w)=\tau\log\big(\phi_\tau(z)\overline{\phi_\tau(w)}\big) + \frac12(\mathcal{Q}_\tau(z)
+\overline{\mathcal{Q}_\tau(w)}),
\]
with an appropriate choice of branch cut for the logarithm. The precise result is
contained in Proposition~\ref{prop:zwexp} below. 
We remark that the right-hand side is very well understood 
for \(z\) and \(w\) in the bulk of \(\mathcal{S}_{M/N}\), and thus
the problem amounts to a concrete inversion problem for an oscillatory integral, 
which should be suitable to approach with analytic microlocal techniques. 
The above reduction and the algorithmic determination 
of the coefficients in \eqref{eq:asymp-u} 
are presented in Sections~\ref{s:prel} through \ref{s:algorithm}.

The elementary inversion algorithm presented here is meant as a proof of concept,
and at this stage does not lead to improved estimates for the 
error terms in \eqref{eq:OP-asymp}. 
However, by analogy with the developments \cites{DHS,RSN,Deleporte21,Charles21}
around Bergman kernel expansions, and with 
elementary inversion problems for Gaussian integrals
\begin{equation}
\label{eq:Gaussian-int-eq}
\int e^{-(x-t)^2/\hbar}a_\hbar(t)dt=b(x),\qquad \hbar\to 0
\end{equation}
we expect that the inversion problem can be solved up to exponential accuracy,
thus leading to exponential precision in \eqref{eq:OP-asymp-full}.
For the model problem \eqref{eq:Gaussian-int-eq}, 
the naïve inversion readily gives Gevrey-2 bounds
but more sophisticated inversion techniques show that the equation can be solved
within the Gevrey-1 class for appropriate right-hand sides \(b\), see \cites{Lutz99,Hall06}.
We plan to explore this in future work. 

We consider the main contributions of this paper to be the overall method,
including the stability result Theorem~\ref{thm:stability} and the reduction to
an oscillatory integral inversion, cf.~Section~\ref{s:off-diag}.

To illustrate the method, we also derive the explicit asymptotics 
for the leading coefficients \(\gamma_{n,N}\) of \(P_{n,N}\) up to order \(\bigO(N^{-1})\),
valid for so-called {\em regular Hele--Shaw potentials}, i.e., potentials with
\(\Delta Q=1\) on a neighborhood of a fixed droplet \(\mathcal{S}_{\tau_0}\), 
such that \(\partial \mathcal{S}_{\tau}\) remain analytic Jordan curves for all
\(\tau\) in some open neighborhood of \(\tau_0\).
For the formulation, we let \(\kappa(z)\) be the 
curvature of \(\partial\calS_\tau\) at \(z\), where \(\tau=\tau(z)\) is the
unique parameter such that \(z\in\partial\mathcal{S}_\tau\). 
We denote by \(\omega_{\infty,\tau}\) the harmonic measure for
\(\C\setminus\mathcal{S}_\tau\) relative to the point at infinity, 
by \(\mathrm{Cap}(S)\) the logarithmic capacity of a set \(S\), and by \(\partial_s\) the tangential derivative along \(\partial \mathcal{S}_\tau\).

\begin{thm}
\label{thm:2-term-main}
Suppose that \(Q\) is a regular Hele--Shaw potential.
Then, as \(n\) and \(N\) tend to infinity with \(n=\tau N\) and 
\(|\tau-\tau_0|\) small enough,
\begin{multline}
\log\gamma_{n,N}^2=N \int_{\partial\mathcal{S}_\tau} Qd\omega_{\infty,\tau} 
-(2\tau N+1)\log\mathrm{cap}(\mathcal{S}_\tau)+
\frac12\log N-\frac12\log(2\pi)
\\ +\frac1{24N}\int_{\partial\mathcal{S}_\tau}\Big[\kappa^2-3|\phi_\tau'|^2
-3\big(\partial_s\log|\phi_\tau'|\big)^2\Big]\,d\omega_{\infty,\tau}
+\bigO(N^{-2})
\end{multline}
\end{thm}
Closely related formulas are contained in the recent work \cite{BYY} by Byun, Yang and Yoo 
for a specific potential, and our calculations were inspired by their formulas. 
See also \cites{BHWY,LW} for related calculations.

\subsection{Stability of resolutions of identity}
\label{s:stability}
Our approach is inspired by the following 
basic fact in the Hilbert space setting. 

\begin{claim}
\label{claim:hbs}
Let $\{x_j\}$ be a Schauder basis of a separable Hilbert space $H$, 
and denote by ${\bf P}_j$ the associated projection operators 
${\bf P}_j= \langle \cdot,x_j \rangle_H x_j$. 
Then $\{{\bf P}_j\}_j$ supplies a resolution of identity in $H$, i.e.
\[ \sum_{j \geq 1} {\bf P}_j = \text{id}_H \]
if and only if $\{x_j\}$ is an orthonormal basis.
\end{claim}

\begin{proof}
The proof is elementary, but we provide it with details since it will inspire some 
arguments below. 
The {\em if} direction is immediate. We therefore assume
that $\{{\bf P}_j\}_j$ supplies a resolution of identity, and proceed
to prove that $\{x_j\}$ is an orthonormal basis.
We will first prove that $\{x_j\}$ is an orthogonal set. 
For any $u \in H$, we have
\[ u = \text{id}_H u = \sum_{j \geq 1} {\bf P}_j u. \]
Fix $l \geq 1$, then by the Schauder property there 
exists a non-zero vector $u_l \in H$ that is orthogonal 
to the collection $\{x_j: j \neq l\}$. Then, since ${\bf P}_j u_l = 0$ 
for $j \neq l$, we have that
\[
u_l = \sum_{j \geq 1} {\bf P}_j u_l = {\bf P}_l u_l 
= \langle u_l, x_l \rangle_H x_l .
\]
Hence $x_l$ is parallel to $u_l$, which implies that $x_l$ is also orthogonal to the collection $\{x_j: j \neq l\}$. We have then proved that $\{x_j\}$ is an orthogonal set.

To finish the proof, we just need to show that $\{x_j\}$ is also normalized. 
Since ${\bf P}_j x_l =0$ for $j \neq l$, 
\[
x_l = \text{id}_H x_l = \sum_{j \geq 1} {\bf P}_j x_l = {\bf P}_l x_l = \Vert x_l \Vert_H^2 x_l
\]
which implies $\Vert x_l \Vert_H=1$ for all $l \geq 1$.
\end{proof}

To see how this would apply to our context, suppose for simplicity that the polynomials
are dense in the Fock-type space \(A^2(\C, e^{-NQ}dA)\) of entire functions in 
\(L^2(\C,e^{-NQ}dA)\) and that we are able to construct a Schauder basis \(\{q_{n,N}\}_{n\ge 0}\) of polynomials 
with \(\mathrm{deg}(q_{n,N})=n\) for the space
\(A^2(\C, e^{-NQ}dA)\), such that
\begin{equation}
\label{eq:kernel-L-infty}
L_{N}(z,w):=\sum_{n\ge 0} q_{n,N}(z)\overline{q_{n,N}(w)}e^{-\frac{N}{2}(Q(z)+Q(w))}
\end{equation}
coincides with the weighted reprodicing kernel
\begin{equation}
\label{eq:weighted-kernel-def}
K_{N}(z,w)= \sum_{n\ge 0} P_{n,N}(z)\overline{P_{n,N}(w)}e^{-\frac{N}{2}(Q(z)+Q(w))}
\end{equation}
exactly.
The above claim would then imply that \(\{q_{n,N}\}_{n\ge 0}\) coincides with 
the sequence of orthonormal polynomials. We remark that, by a familiar polarization argument, it would suffice to check the equality
\(L_N(z,w)=K_N(z,w)\) along the diagonal in \(\C^2\).

Short of finding the orthonormal basis explicitly, we do not see any hope to
construct a reproducing kernel of the form \eqref{eq:kernel-L-infty} exactly. 
However, the large \(N\)-asymptotics of \(K_N(z,w)\) is well understood, and it turns out to be
rather straightforward to find a sequence \(\{q_{n,N}\}_n\) such that \(L_N(z,w)\) matches that asymptotic
expansion up to arbitrary degree of precision. One may then hope to conclude
that this forces \(\{q_{n,N}\}_n\) to be approximately orthonormal in an appropriate sense.

To carry out this idea, it turns out to be advantageous to work in the finite-dimensional
setting with the truncated kernels \(K_{M,N}\), which we approximate by kernels
\(L_{M,N}\) given by \eqref{eq:kernel-L}.
We will need a version of Claim~\ref{claim:hbs} which states that if
\(L_{M,N}(z,w)\) is a suitable approximation of \(K_{M,N}(z,w)\), then
the polynomials \(q_{n,N}\) are correspondingly approximately orthogonal, 
and thus close to the true orthogonal polynomials. 
To avoid dealing with the complicated boundary behavior of \(K_{M,N}(z,w)\), 
will also need to localize both in degree and in space. 
This is accomplished in the following result which, although quite simple,
we consider to be one of the main results of this paper.
Our argument requires that the Gram matrix
\[
G_{M,N}=\big(\left\langle q_{j,N},q_{k,N}\right\rangle_{L^2(\C,e^{-NQ}dA)}\big)_{j,k=0}^M
\] 
satisfies a certain quantitative non-degeneracy condition, which is conveniently ensured by 
starting sufficiently close to an orthonormal basis. More preciely, we require that
\begin{equation}
\label{eq:weak-approx-orth}
\big|\langle q_{j,N},q_{k,N}\rangle_{L^2(\C, e^{-NQ}dA)}-\delta_{j,k}\big|\le c_N(|j-k|)),
\quad\lim_{N\to\infty}\sum_{\ell\ge 0} \left|c_N(\ell)\right| =0
\end{equation}
for \(0\le j,k\le M\). 

We fix two nested compact intervals \(I\Subset J\Subset (0,\infty)\) 
such that \(Q\) is \(\tau\)-admissible for all \(\tau\in J\) in the sense
of \cite{HedenmalmWennmanActa}*{Definition~1.2}.
Let \(\mathcal{N}\) be an annular neighborhood of 
\(\bigcup_{\tau\in I}\partial\mathcal{S}_\tau\) contained in 
\(\bigcup_{\tau\in J}\partial\mathcal{S}_\tau\),
and suppose that \(\tau_1>\max_{J}\tau\) and write
\(M=\tau_1 N\).

\begin{thm}
\label{thm:stability}
Let \(\{q_{n,N}\}_{n\le M}\) be a 
sequence of polynomials with \(\operatorname{deg}q_{n,N}=n\) which satisfies \eqref{eq:weak-approx-orth}. 
Assume moreover that there exist positive constants \(c\) and \(C\) such that
\(\int_{\C\setminus \mathcal{N}}|q_{n,N}|^2 e^{-NQ}dA\le Ce^{-cN}\) whenever 
\(\tau=\frac{n}{N}\in J\).
If, for some sequence \(\epsilon_N\) of positive reals, the kernel
\(L_{M,N}(z,w)\) given by \eqref{eq:kernel-L} satisfies
\begin{equation}
\label{eq:approx-L-K}
\sup_{w\in\mathcal{N}}\big\lVert K_{M,N}(\cdot,w)-L_{M,N}(\cdot,w)\big\rVert_{L^2(\C,dA)}
\le \epsilon_N,
\end{equation}
then there exists \(d>0\) such that for any polynomial \(r\) 
with \(\operatorname{deg} r\le n-1\), we have
\[
\left|\langle q_{n,N},r\rangle_N\right|=\bigO\big((\epsilon_N+e^{-dN}) \lVert r\rVert_N\big)
\]
as \(n=\tau N\to\infty\) and the implicit constant is uniform for \(\tau\in I\).
\end{thm}

In particular, under the relatively weak a priori condition
\eqref{eq:weak-approx-orth}, the assumption that \(\{q_{n,N}\}_{n\le M}\) induces an approximate resolution of 
identity to order \(\bigO(\epsilon_N)\), provided this does not decay faster than exponentially,
would imply that \(q_{n,N}\) is in fact 
approximately orthogonal to the same order.
We will ensure that \eqref{eq:weak-approx-orth} is satisfied by
choosing the \(q_{n,N}\) to conform with the known leading order asymptotics 
of the orthogonal polynomials from \cite{HedenmalmWennmanActa}.
Apart for this initial input, our method leads to an independent proof of the asymptotic expansion \eqref{eq:OP-asymp}. The main point, however, is that we believe it may be
possible to reach exponential accuracy in \eqref{eq:approx-L-K} which would in turn
imply that the zeros of \(P_{n,N}\) do not approach \(\partial\mathcal{S}_\tau\).

\begin{rem}
In the context of classical Bergman spaces \(A^2(D, dA)\)
corresponding to unweighted area measure on a Jordan domain \(D\), the asymptotics of the associated
orthogonal polynomials \(\{P_k\}_{k\ge 0}\) can be extracted from exact formulas for the Bergman kernel \(K_{D}(z,w)\).
This idea is due to Miña-Díaz, see \cite{MinaDiazIMRN}*{Theorem~2.1.2} and \cite{MinaDiazWennmanJAT}*{Theorem~2.2}. 
We are not aware of any such results in the presence of weights, and 
one of initial goals of this project was to find a substitute method. 
While we do not extract the orthogonal polynomials from the kernel per se, 
the idea is similar in that we use known properties of the kernel to deduce asymptotic 
information of the individual orthogonal polynomials.
\end{rem}

\section{Proof of Theorem~\ref{thm:stability}}

Before we proceed with the proof, we record two elementary lemmas. Informally, 
the first one states that under the a priori condition \eqref{eq:weak-approx-orth},
an element of \(A_M(\C,e^{-NQ}dA)\) of unit norm 
which is orthogonal to all \(q_{n,N}\) except \(q_{\ell_0,N}\) must have substantial
inner product with \(q_{\ell_0,N}\).

\begin{lem}
\label{lem:Gershgorin}
Assume that the conditions of Theorem~\ref{thm:stability} hold and let
\(\{f_{n,N}\}_{n=0}^{M}\) be a sequence of polynomials in \(A_M(\C,e^{-NQ}dA)\) such that
\(\lVert f_{n,N}\rVert_N=1\) while
\[
\langle f_{j,N},q_{k,N}\rangle_N=0,\qquad j\ne k.
\] 
Then
\[
\langle f_{k,N},q_{k,N}\rangle_N=1+o(1)
\] 
uniformly for \(k=0,\ldots,M\) as \(N\to \infty\).
\end{lem}

\begin{proof}
We let \(G=G_{M,N}\) denote the Gram matrix 
\(G_{jk}=\langle q_{j,N},q_{k,N}\rangle_N\), and define
a sequence of polynomials by
\[
g_{j,N}=\sum_{\ell=0}^M (G^{-1})_{j\ell}q_{\ell,N}.
\]
Then
\[
\langle g_{j,N},q_{k,N}\rangle_N=\sum_{\ell=0}^M (G^{-1})_{j\ell} \langle q_{\ell,N},q_{k,N}\rangle_N=
\sum_{\ell=0}^M (G^{-1})_{j\ell} G_{\ell k}=\delta_{j,k},
\]
where the last equality expresses the biorthonormality of the rows of \(G^{-1}\) and the 
columns of \(G\).
The desired biorthogonal system \(\{f_{n,N}\}_{n=0}^M\) is then obtained by putting 
\(f_{n,N}=\frac{1}{\lVert g_{n,N}\rVert_n}g_{n,N}\). Up to multiplication by 
unimodular constants, the \(f_{n,N}\) are uniquely determined by the biorthogonality conditions.

A direct computation involving the Gram matrix shows that
\begin{equation}
\label{eq:fq-inner-prod}
\langle f_{k,N},q_{k,N}\rangle_N=\frac{1}{\lVert g_{k,N}\rVert_N}=\sqrt{G^{-1}_{kk}}.
\end{equation}
Next, a standard Rayleigh quotient argument shows that the diagonal elements \(G^{-1}_{kk}\) of the
inverse of \(G\) lie inside the convex hull of the (real) spectrum 
of \(G^{-1}\), which by the spectral mapping theorem equals the interval
\[
\big[\lambda_{min}(G^{-1}), \lambda_{max}(G^{-1})\big]
=\big[\lambda_{max}(G)^{-1}, \lambda_{min}(G)^{-1}\big].
\]
By Gershgorin's circle theorem, each eigenvalue of \(G\) lies in a
circle \(\mathbb{D}(G_{kk},r_k)\), \(1\le k\le n\), where \(r_k\) is the off-diagonal row-sum
\[
r_k=\sum_{j\ne k}|G_{j,k}|.
\] 
By assumption, the sum of \(r_k\) and the deviation \(|G_{kk}-1|\) of the diagonal elements from 1 
is bounded above by \(\lVert c_N\rVert_{\ell^1}\), which by assumption tends to \(0\) as \(N\to\infty\).
We thus find that
\[
\sqrt{G^{-1}_{kk}}=1+O\left(\lVert c_N\rVert_{\ell^1(\mathbb{N})}\right)
\]
as \(N\to\infty\). 
Combining this with \eqref{eq:fq-inner-prod}, the claim follows.
\end{proof}

The following lemma asserts that polynomials orthogonal to \(\mathrm{Pol}_n\)
in \(L^2(\C, e^{-NQ}dA)\)
have to have exponentially small weighted modulus 
deep inside the droplet \(\mathcal{S}_\tau\),
\(\tau=n/N\).

\begin{lem}
\label{lem:interior-control-OP}
Assume that \(P\in \mathrm{Pol}_M(\C)\) is orthogonal to \(\mathrm{Pol}_n\) for some \(n<M\),
and put \(\tau=n/N\).
Then, for any fixed \(\delta>0\), there exist constants \(C,c>0\) independent of \(N\) such that
\[
\sup_{d(z,\mathcal{S}_\tau^c)\ge \delta}|P(z)|^2 e^{-NQ(z)}\le Ce^{-c N}\lVert P\rVert_N^2.
\]
\end{lem}
\begin{proof}
On the set \(\{z:d(z,\mathcal{S}_\tau^c)\ge \delta\}\) the polynomial Bergman kernels
\(K_{n,N}\) and \(K_{M,N}\) agree to exponential accuracy in the sense that
\[
\sup_{d(z,\mathcal{S}_\tau^c)\ge \delta}
\big| K_{n,N}(z,z)-K_{M,N}(z,z)\big| \le Ce^{-c N},
\]
see Claim~\ref{claim:pol-approx-Bergmankernel} below.
Calculating the inner products and using the reproducing property, we deduce that
\[
\sup_{d(z,\mathcal{S}_\tau^c)\ge \delta}
\lVert K_{n,N}(\cdot,z)-K_{M,N}(\cdot,z)\rVert_{L^2(\C,dA)}^2 \le Ce^{-c n}.
\]
By the reproducing property of \(K_{M,N}\) and by the orthogonality 
of \(P\) to \(\mathrm{Pol}_n\),
\[
|P(z)|^2e^{-nQ(z)}=\big|\langle P e^{-nQ/2},K_{M,N}(\cdot,z)-K_{n,N}(\cdot,z)\rangle_{L^2(\C,dA)}\big|^2
\le Ce^{-c n}\lVert P\rVert_{L^2(\C, e^{-nQ}dA)}^2,
\]
and thus the proof is complete.
\end{proof}

\begin{proof}[Proof of Theorem~\ref{thm:stability}]
We are now ready for the proof of our main technical result. 
We let \(r\) be a polynomial of degree \(n-1\) or less, and proceed to
estimate the inner product \(\langle q_{n,N},r\rangle_{L^2(\C, e^{-NQ}dA)}\). 

We denote by \(\{f_{n,N}\}_{n\le M}\) the biorthogonal sequence from the proof of Lemma~\ref{lem:Gershgorin}. 
Note first that \(f_{n,N}\) is orthogonal to \(r\). Indeed, this follows from 
the biorthogonality of \(\{f_{n,N}\}_{n\le M}\) and \(\{q_{n,N}\}_{n\le M}\) 
together with the fact that \(\{q_{j,N}\}_{j\le n-1}\)
spans \(\mathrm{Pol}_{n-1}\). 

We proceed to show that, on the region where the mass of \(r\) is concentrated,
\(q_{n,N}\) is essentially a constant multiple of \(f_{n,N}\), and hence almost orthogonal to \(r\). 
More precisely:

\begin{enumerate}[leftmargin=.6cm]
\item[{\rm (i)}] On the set \(\mathcal{N}\) we have that
\begin{align}
f_{n,N}(z)e^{-NQ(z)/2}&=\langle f_{n,N}e^{-NQ/2},K_{M,N}(\cdot, z)\rangle_{L^2(\C,dA)}\\
&=\langle f_{n,N}e^{-NQ/2},L_{M,N}(\cdot, z)\rangle_{L^2(\C,dA)} + \bigO(\epsilon_N)\\
&= \langle f_{n,N},q_{n,N}\rangle_{N} q_{n,N}(z) e^{-NQ(z)/2}+ \bigO(\epsilon_N),
\end{align}
where the second equality is due to our assumption that \(L_{M,N}\) approximates
\(K_{M,N}\), and the 
last equality follows from the fact that \(f_{n,N}\) is orthogonal
to all basis elements generating the kernel \(L_{M,N}\) except for \(q_{n,N}\).

\item[{\rm (ii)}] On \(\mathcal{S}_\tau\setminus \mathcal{N}\), both \(f_{n,N}e^{-NQ/2}\) and
\(q_{n,N}e^{-NQ/2}\) are exponentially small. The former is small by Lemma~\ref{lem:interior-control-OP}
and the latter by assumption. 

\item[{\rm (iii)}] By the Bernstein--Walsh inequality and the degree bound
\(\operatorname{deg} r\le n-1\le \tau N\), we see that \(r e^{-NQ/2}\) 
satisfies 
\[
\int_{\C\setminus(\mathcal{S}_\tau\cup \mathcal{N})}|r|^2e^{-NQ}dA=\bigO\big(e^{-dN}\lVert r\rVert_{N}^2\big).
\] 
Moreover, the same inequality shows that \(|q_{n,N}|e^{-NQ/2}\) and \(|f_{n,N}|e^{-NQ/2}\) are both uniformly \(\bigO(\sqrt{N})\).
\end{enumerate}

\noindent We turn to estimating the inner product of \(q_{n,N}\) and \(r\), which is the same
as the inner product of \(g_{n,N}:=q_{n,N}-cf_{n,N}\) and \(r\) for any constant \(c\).
We decompose this as
\[
\begin{aligned}
\langle q_{n,N},r\rangle_{N}&=\langle g_{n,N},1_{\mathcal{S}_\tau\setminus \mathcal{N}}r\rangle_{N} +\langle g_{n,N},1_{\mathcal{N}}r\rangle_{N}
+\langle g_{n,N},1_{\C\setminus(\mathcal{S}_\tau\cup \mathcal{N})}r\rangle_{N} \\
&=:I_1+I_2+I_3,
\end{aligned}
\]
and note that in view of item {\rm (iii)} above, 
an application of the Cauchy--Schwarz inequality
immediately yields that 
\(I_3=\bigO(e^{-dN}\lVert r\rVert_N)\) as \(N\to\infty\).
Similarly, from item {\rm (ii)} we gather that
\[
I_1=\bigO(e^{-dN}\lVert r\rVert_N)
\]
as \(N\to\infty\).
By Lemma~\ref{lem:Gershgorin} we have that \(\langle f_{n,N},q_{n,N}\rangle_{N}=1+o(1)\),
so if we choose \(c=1/\langle f_{n,N},q_{n,N}\rangle_{N}=1+o(1)\), item {\rm (i)} gives that
\[
\big\lVert 1_{\mathcal{N}}\big(q_{n,N}-cf_{n,N}\big)\big\rVert_N=\bigO(\epsilon_N)
\]
which, in turn, implies that
\[
I_2=\bigO(\epsilon_N\lVert r\rVert_N).
\] 
We may thus conclude that
\[
\langle q_{n,N},r\rangle_N = \langle q_{n,N}-cf_{n,N},r\rangle_N=
\bigO\Big(\big(\epsilon_N+e^{-dN}\big)\lVert r\rVert_N\Big)
\]
for some positive constant \(d>0\), and thus the proof is complete.
\end{proof}

\section{Construction of the approximate resolution of identity}
\label{s:prel}
\subsection{Construction of weakly orthogonal bases}
\label{s:trial}
As above, we let \(I\Subset J\Subset (0,\infty)\) denote two nested compact
intervals. We assume that \(Q\) is a real-analytic and strictly subharmonic
potential subject to the growth condition \eqref{eq:growth}, such that
\(\partial \mathcal{S}_\tau\) is a real-analytic Jordan curve for \(\tau\in J\).
From this we wish to understand the detailed asymptotics of \(P_{n,N}\)
for \(\tau=n/N\) in the smaller interval \(I\). In view of Theorem~\ref{thm:stability},
it suffices to construct a basis \(\{q_{n,N}\}_{n\le M}\) such that the
associated kernel approximates the true reproducing kernel \(K_{M,N}(z,w)\)
for \(A^2_M(\C,e^{-NQ}dA)\) subject to the weak orthogonality condition~\eqref{eq:weak-approx-orth}. 

Since we only make assumptions about the regularity and topology of the
droplets for \(\tau\in J\), we will only construct \(q_{n,N}\) explicitly
for \(\tau\in J\). For other indices, we simply take \(q_{k,N}=P_{k,N}\).
This will help ensure that the condition \eqref{eq:weak-approx-orth}
is met, but in view of the Bernstein--Walsh estimate and 
Lemma~\ref{lem:interior-control-OP}
they will not interfere with the approximation \eqref{eq:approx-L-K}.

Denote by \(\mathcal{M}\) an smaller annular neighborhood of
\(\bigcup_{\tau \in I}\partial\mathcal{S}_\tau\) which is compactly contained in 
\(\mathcal{N}\). 
We let \(\chi\) denote a smooth cut-off function
which vanishes on the bounded component of \(\C\setminus \mathcal{N}\),
and which is identically equal to \(1\) 
outside the bounded component of \(\C\setminus\mathcal{M}\).
Denote by \(\mathrm{Proj}_{n,N}\) the orthogonal projection of \(L^2(\C,e^{-NQ}dA)\)
onto \(A^2_n(\C,e^{-NQ}dA)\). We will consider \(q_{n,N}\) of the form
\(\mathrm{Proj}_{n,N}[\chi f]\), where
\begin{equation}
\label{eq:f-struct}
f=\phi_\tau^ne^{v_{\tau,N}
+N\mathcal{Q}_\tau/2}
\end{equation}
where \(v_{\tau,N}\) are bounded analytic functions on 
\((\C\setminus \mathcal{S}_\tau)\cup\mathcal{N}\) which are real-valued at infinity. 
A standard application of Hörmander's \(\bar\partial\)-estimates shows that,
for functions of this form we have
\begin{equation}
\label{eq:proj-approx}
\mathrm{Proj}_{n,N}[\chi f]=\chi f + \rho,\qquad \lVert \rho \rVert_N=\bigO(e^{-cN}),
\end{equation}
uniformly on \(\C\). 

\begin{prop}
\label{prop:cond-h0}
For indices \(n\) such that \(\frac{n}{N}\in J\), let
\[
q_{n,N}(z)=\mathrm{Proj}_{n,N}[\chi f]
\]
where \(f\) is given by \eqref{eq:f-struct}.
For indices with \(\frac{n}{N}\notin J\) and \(n\le M\), we let \(q_{n,N}=P_{n,N}\).
If 
\[
\Re v_{\tau,N}=\frac12\log|\phi'(z)| + \frac14\mathbf{P}_\tau\log\frac{\Delta Q(z)}{2\pi}+\bigO(1/N)
\] 
on \(\mathcal{N}\), then
\(\{q_{n,N}\}_{n\le M}\) satisfies the weak orthogonality condition 
\eqref{eq:weak-approx-orth}.
\end{prop}

\begin{proof}
By the orthogonality of \(P_{n,N}\) to \(\mathrm{Pol}_{n-1}\), it suffices to
estimate the inner product of \(q_{n,N}\) with \(\tau=\frac{n}{N}\in J\) with
\(q_{m,N}\) with \(\tau'=\frac{m}{N}\in [0,\max\{\tau:\tau\in J\}]\). 

Suppose without loss of generality that \(n>m\). Then, since
\[
\Re v_{\tau,N}=\frac12\log|\phi'(z)| + \frac14\mathbf{P}_\tau\log\frac{\Delta Q(z)}{2\pi}+\bigO(1/N)
\] 
it follows from Theorem~1.1 in \cite{HedenmalmWennmanActa} that
\[
\int_{\C}q_{n,N}(z)\overline{q_{m,N}(z)}e^{-NQ(z)}dA(z)=
\int_{\C}P_{n,N}(z)\overline{q_{m,N}(z)}e^{-NQ(z)}dA(z)+\bigO\big(1/N\big),
\]
uniformly for all such indices. This is sufficient for nearby indices 
\(n\) and \(m\), say, \(|n-m|\le \sqrt{N}\log N\). 

For indices with 
\(|n-m|> \sqrt{N}\log N\), we want to argue that the mass of the two
wave functions \(|q_{n,N}|e^{-NQ/2}\) and \(|q_{m,N}|e^{-NQ/2}\) concentrate
to disjoint spatial regions, and hence
that the integral of their product is much smaller. More precisely,
it follows from the Bernstein--Walsh inequality that
\[
|q_{m,N}(z)|e^{-NQ(z)/2}\lesssim \sqrt{N}e^{-\frac{N}{2}(Q-\breve{Q}_{\tau'})(z)}
\]
while, by \eqref{eq:proj-approx}, we have
\[
|q_{m,N}(z)|e^{-NQ(z)/2}\lesssim \chi(z) N^{\frac14}e^{-\frac{N}{2}(Q-\breve{Q}_\tau)(z)}
+\bigO(e^{-cN}).
\]
Hence it follows that for indices \(n\) and \(m\) as above,
\[
\begin{aligned}
|q_{n,N}(z)|\,|q_{m,N}(z)|e^{-NQ(z)}&\le C\chi(z) N^{\frac{3}{4}}
e^{-\frac{N}{2}\big((Q-\breve{Q}_\tau)(z)+(Q-\breve{Q}_{\tau'})(z)\big)}
+ \bigO(e^{-cN}) \\
&=\bigO\Big(\chi(z)N^{\frac{3}{4}}e^{-ad(z,\partial\mathcal{S}_\tau)^2-a'd(z,\partial\mathcal{S}_{\tau'})^2}\Big)+ \bigO(e^{-cN})
\end{aligned}
\]
for some constants \(C, c, a\) and \(a'>0\),
where the last step follows from a
Taylor series expansion of the two terms in the exponent. 
Integrating this expression and completing the square in the exponent, 
we arrive at
\[
\int_{\C}|q_{n,N}(z)|\,|q_{m,N}(z)|e^{-NQ(z)}dA\le 
\bigO\big(C' N^{\frac{3}{4}}e^{-cN|\tau-\tau'|^2}\big)+\bigO\big(e^{-cN}\big),
\]
and the right-hand side is of order \(\bigO(N^{-k})\) for any
fixed \(k>0\). In particular it follows that
\[
\big|\langle q_{n,N},q_{m,N}\rangle_N\big|\le c_N(m-n)=
\begin{cases} \bigO\big(1/N\big),& |\tau-\tau'|\le \log N/\sqrt{N}, \\ 
\bigO\big(1/N^{2}\big),& |\tau-\tau'|> \log N/\sqrt{N}\end{cases}.
\]
This initially holds for \(\tau=\frac{n}{N}\in J\) and \(\tau'=\frac{m}{N}<\tau\), but 
it clearly extends to smaller indices when \(q_{n,N}=P_{n,N}\) and \(m<n\).
Since \eqref{eq:weak-approx-orth} involves summing over at most \(M=\bigO(N)\) 
indices, the proof is complete.
\end{proof}

If we consider \(v_{\tau,N}\) of the form
\begin{equation}
\label{eq:u-exp}
v_{\tau,N}=\sum_{j=0}^{k_0}N^{-j}\widehat{v}_{j,\tau},
\end{equation}
then the weak orthogonality condition 
\eqref{eq:weak-approx-orth} amounts to picking
\begin{equation}
\label{eq:u0-def}
\Re \widehat{v}_{0,\tau}=\frac12\log|\phi'(z)| + \frac14\mathbf{P}_\tau\log\frac{\Delta Q(z)}{2\pi}.
\end{equation}
This, together with the normalization \(\Im \widehat{v}_{0,\tau}(\infty)=0\), 
determines \(\widehat{v}_{0,\tau}\) uniquely.

\begin{rem}
\label{rem:cut-off-localization}
Let \(\chi\) be a smooth cut-off function with compact support in \([0,\infty)\),
which vanishes off \(J\) and which is identically 1 on a neighborhood of \(I\Subset J\).
Then it follows from the Bernstein--Walsh lemma and Lemma~\ref{lem:interior-control-OP}
that 
\[
\sup_{w\in\mathcal{N}}\Big\lVert L_{M,N}(\cdot,w)-e^{-\frac{N}{2}(Q(\cdot)+Q(w))}\sum_{n\ge 0}\chi(n/N)q_{n,N}(\cdot)\overline{q_{n,N}(w)}\Big\rVert_N=\bigO(e^{-\delta N})
\]
for some \(\delta>0\). Thus, as long as \(w\in\mathcal{N}\), it suffices to work with those
indices \(n\) for which we construct the basis elements \(q_{n,N}\) \enquote{by hands}.
\end{rem}

\subsection{Bergman kernels expansions}
We briefly recall known results on semiclassical Bergman kernel asymptotics.
We work under the standing assumptions that \(Q\) is a real-analytic and strictly subharmonic potential,
subject to the growth condition \eqref{eq:growth} from below at infinity.

We will use the following two claims. For the formulation of the first, denote by
\(A(z,w)\) the polarization of \(Q\). That is, the unique Hermitian-analytic function
defined on a neighborhood of the diagonal in \(\C\times \C\) for which
\(A(z,z)=Q(z)\). We denote by \(K_N(z,w)\) the reproducing kernel for the
subspace of \(L^2(\C,dA)\) consisting of functions \(f(z)e^{-NQ(z)/2}\) with \(f\)
entire.

\begin{claim}
\label{claim:full-asymp-exp}
Fix a compact set \(K\subset \C\). There exist Hermitian-analytic functions \(\{b_j(z,w)\}_{j\ge 0}\) positive numbers \(\epsilon, \delta, r>0\), 
and a smooth radial cut-off function \(\chi\) which equals 1 on \(B(0,r)\) and vanishes outside \(B(0,2r)\), such that 
\[
K_N(z,w)=\chi(z-w) N e^{NA(z,w)-\frac{N}{2}(Q(z)+Q(w))}
\sum_{j=0}^{\lfloor \epsilon N\rfloor} N^{-j}b_j(z,w)+ \mathcal{E}_N(z,w),
\]
where
\[
\lVert \mathcal{E}_N(\cdot, w)\rVert_{L^2(\C,dA)}=\bigO\big(e^{-\delta N}\big)
\]
uniformly for all \(w\in K\). Moreover, the coefficients satisfy the bound
\[
|b_j(z,w)|\le C^{j+1} j!
\]
on some neighborhood of the diagonal in \(K\times K\).
\end{claim}

Semiclassical asymptotic analysis of Bergman kernels has a long history which we will not go into here.
This particular version is extracted from \cite{DHS}, see in particular Corollary 1.2 and Equations (A.7) and (A.18)--(A.21) therein.

The first three coefficients are determined by the diagonal restrictions
\[
b_0(z,z)=\Delta Q(z),\quad b_1(z,z)=\frac12 \Delta\log\Delta Q(z),\quad b_2(z,z)=\frac16\Delta\bigg(\frac{\Delta\log\Delta Q}{\Delta Q}\bigg).
\]
We also note that if \(\Delta Q\equiv 1\) on a neighborhood of \(K\), then 
\(b_0(z,w)\equiv 1\) holds for \(z\) and \(w\) on the interior of \(K\), 
while \(b_j(z,w)\equiv 0\) there for all \(j\ge 1\).

\begin{claim}
\label{claim:pol-approx-Bergmankernel}
Let \(K\) be a compact subset of \(\mathcal{S}_\tau\). Then there exists \(c>0\) such that
\[
\sup_{z\in K}\big|K_{M,N}(z,z)-K_N(z,z)\big|=\bigO(e^{-cN})
\]
as \(n=\tau N\to\infty\).
\end{claim}

\begin{proof}
This follows by a standard polynmomial approximation procedure involving Hörmander's weighted \(L^2\)-estimates for the 
\(\bar\partial\)-operator, cf.~\cite{AHM-CPAM}*{Section~4}. One applies the estimates with the envelope
\[
\check{Q}_\tau(z):=\sup\big\{u(z):u \text{ subharmonic}\; u\le Q,\; u(z)\le \tau\log|z|^2 \text{ at infinity}\big\}
\]
in place of \(Q\). The key observation is that \(\check{Q}_\tau=Q\) on \(\mathcal{S}_\tau\), so in particular this
holds on a neighborhood of the compact set \(K\).
\end{proof}

\section{Off-diagonal asymptotics}
\label{s:off-diag}
The main goal of this section is to analyse the asymptotics of our trial kernel $L_{M,N}(z,w)$ when $(z,w)$ does not belong to the diagonal of $\C^2$. Specifically, we will show that there exist $\varepsilon>0$ depending only on $Q$ and Hermitian analytic functions $b_j(z,w)$ such that for any fixed integer \(\kappa\ge 1 \), uniformly for \(w\in\mathcal{N}\)
\begin{equation}
L_{M,N}(z,w) = 
N e^{N A(z,w) - \frac{N}{2}(Q(z)+Q(w))} \Big(b_0(z,w) +\ldots + \frac{b_{\kappa-1}(z,w)}{N^{\kappa-1}} +\mathrm{O}\big(\frac{1}{N^{\kappa}}\big)\Big)
\end{equation}
if $| z-w |<\varepsilon$,
where $A(z,w)$ denotes the polarization of $Q(z)$, 
and otherwise
\[
L_{M,N}(z,w)=\mathcal{O}(e^{-cN}).
\] 
First of all we write the trial kernel in a more explicit form. Following the discussion in 
Section \ref{s:trial},
we know that
\[ L_{M,N}(z,w) 
= \sum_{n\ge 0} \chi(n/N)q_{n,N}(z) \overline{q_{n,N}(w)} e^{-\frac{N}{2}(Q(z)+Q(w))}
+\bigO(e^{-\delta N}), \]
where, for the relevant indices \(n\) such that \(n/N\in J\), 
$(q_{n,N})$ are polynomial approximations of the functions
\[ f_{n,N}= N^{\frac14} \phi_\tau^n e^{v_{\tau,N} + (N/2)\mathcal{Q}_\tau},\qquad n=\tau N \in \N, \]
where $v_{\tau,N}$ are bounded analytic functions which are real at infinity. For simplicity, we will denote $v_{\tau,N}$ simply by $v_\tau$ from now on. Putting together the two equations above, we obtain a new formula for the trial kernel, which holds up to the error given by our polynomial approximation: for \(w\in\mathcal{N}\),
\begin{equation}
\label{eq:lnprime}
L_{M,N}(z,w)= \sqrt{N} \sum_{n\ge 0}\chi\big(\tfrac{n}{N}\big) e^{v_{\tau(n,N)}(z)+\overline{v_{\tau(n,N)}(w)}} e^{N\left(V_{\tau(n,N)}(z,w)-\frac12(Q(z)+Q(w))\right)}+ \mathcal{O}(e^{-cN}),
\end{equation}
where \(\tau(n,N)=n/N\) and where the phase function $V_\tau$ is given by
\begin{equation}
\label{eq:vtau}
V_\tau(z,w)=\tau\log(\phi_\tau(z)
\overline{\phi_\tau(w)})+\frac12\left(\mathcal{Q}_\tau(z)
+\overline{\mathcal{Q}_\tau(w)} \right).
\end{equation}

We observe that, while $N V_\tau(z,w)$ is a single-valued holomorphic function on a neighbourhood of $\calS_\tau^c$ when $\tau = n/N$ for an integer \(n\), the same is not true for any $\tau \in \R$. In order to study the asymptotic behaviour of our trial kernel, we want to approximate the sum in \eqref{eq:lnprime} with an integral in $\tau$. This necessitates making different choices of the branch of logarithm in 
\eqref{eq:vtau} depending on the position of \(z\) and \(w\). We will follow the following conventions: for \((z,w)\) such that \(\phi_\tau(z)\overline{\phi_\tau(w)}\) remains bounded
away from the negative real axis, we take the principal branch of the logarithm with branch cut 
along \((-\infty,0]\). For \((z,w)\) such that \(\phi_\tau(z)\overline{\phi_\tau(w)}\) lies in a sector around the negative real axis, we choose the branch cut along \([0,+\infty)\). Notice that
for \((z,w)\) close to the diagonal, where we will derive accurate asymptotics, 
we always work with the former choice.

When the branch needs to be specified, we denote the two choices of the phase function \(V_\tau\) 
by \(V_\tau^+\) and \(V_\tau^{-}\) respectively. When the branch is clear from context, we will omit the superscript altogether. 

The first step towards our integral approximation of \eqref{eq:lnprime} is a computation of the first derivative of the phase function $V_\tau(z,w)$.

\begin{lem}
\label{lem:dervt}
For any of the two choices of the branch of the logarithm, we have that
\begin{equation}
\label{eq:dervt}
\partial_\tau V_\tau(z,w)= \log \big(\phi_\tau(z)\overline{\phi_\tau(w)}\big).
\end{equation}
\begin{proof}
We give the proof under the assumption that the branch cut lies along the negative real axis. 
The other case is entirely nalogous.

Since the boundaries $\partial \calS_\tau$ move according to a a non-degenerate Hele-Shaw flow, we find that for any $\varepsilon>0$ 
there exists $z_\varepsilon \in \partial \calS_\tau$ such that $z= z_\varepsilon + \eta_\varepsilon$, with $\eta_\varepsilon=\mathcal{O}(\varepsilon)$. We will denote
\[ \breve{Q}_\tau(z) = \tau \log |\phi_\tau(z)|^2 + \re \mathcal{Q}_\tau(z) \]
so that
\[
\breve{Q}_\tau(z)+\breve{Q}_\tau(w)=2\Re V_\tau(z,w).
\]
Performing a first order Taylor expansion on the function $Q-\breve{Q}_\tau$: 
\begin{equation}
\label{eq:taylorq}
(Q - \breve{Q}_{\tau + \varepsilon})(z_\varepsilon + \eta_\varepsilon) = \\
(Q-\breve{Q}_{\tau + \varepsilon})(z_\varepsilon) + \partial_z (Q-\breve{Q}_{\tau + \varepsilon})(z_\varepsilon) \eta_\varepsilon + \mathcal{O}(\eta_\varepsilon^2).
\end{equation}

We now observe that, since $z_\varepsilon \in \partial \calS_{\tau+\varepsilon}$, we have
\[ (Q-\breve{Q}_{\tau + \varepsilon})(z_\varepsilon) = (Q-\breve{Q}_\tau)(z) = 0 \]
and also
\[ \partial_z (Q-\breve{Q}_{\tau + \varepsilon})(z_\varepsilon) = 0.\]
Then \eqref{eq:taylorq} becomes
\[ (Q-\breve{Q}_{\tau + \varepsilon})(z) - (Q-\breve{Q}_\tau)(z) = \mathcal{O}(\varepsilon^2). \]
This means that $\partial_\tau (Q-\breve{Q}_\tau)(z) = 0$ for $z \in \partial\calS_\tau$, and thus 
$\partial_\tau \re V_\tau(z,w) = 0$ for $(z,w)\in \partial \mathcal{S}_\tau\times \mathcal{S}_\tau$. Now we know that $\re \mathcal{Q}_\tau(z) = \tau \log \vert z \vert + \mathcal{O}(1) $ at infinity
and
\[ \partial_\tau \Re V_\tau(z,w) = \log \big(\phi_\tau(z)\overline{\phi_\tau(w)}\big) 
+ \tau \partial_\tau \log \big(\phi_\tau(z)\overline{\phi_\tau(w)}\big) 
+ \frac12 \partial_\tau \big(\mathcal{Q}_\tau(z)+ \overline{\mathcal{Q}_\tau(z)}\big), \]
so the function
\[ \partial_\tau V_\tau(z,w) - \log \big(\phi_\tau(z)\overline{\phi_\tau(w)}\big) \]
is a bounded holomorphic function on \((\C\setminus\mathcal{S}_\tau)\times (\C\setminus\mathcal{S}_\tau)\) whose real part vanishes on $\partial \calS_\tau$. 
This implies that $\partial_\tau V_\tau(z,w) - \log \big(\phi_\tau(z)\overline{\phi_\tau(w)}\big)$
is a purely imaginary constant. By the Hermitian symmetry of $V_\tau(z,w)$, this constant vanishes and the claim follows.
\end{proof}
\end{lem}

We observe that
\[ (Q - \breve{Q}_\tau)(z) = \re (Q(z) - V_\tau(z,z)), \]
so the function $Q - \breve{Q}_\tau$ is the real part of the phase function on the diagonal. An immediate consequence of Lemma \ref{lem:dervt} is that
\[ \partial_\tau (Q - \check{Q}_\tau)(z) = \partial_\tau \re (Q(z) - 2 \mathcal{V}_\tau(z)) = - \log |\phi_\tau(z) |^2. \]

We then get the following

\begin{cor}
\label{cor:qcrit}
For a fixed $z$, $(Q-\breve{Q}_{\tau})(z)$ has a unique critical point, $\tau(z)$, with respect to $\tau$. The number $\tau(z)$ can also be identified as the unique value of $\tau$ for which $z$ belongs to $\partial \mathcal{S}_{\tau}$.
\end{cor}

Now that we have information about the critical points of the phase function for $z=w$, using the implicit function theorem we can study the critical points of $V_\tau$ in the case in which $z$ and $w$ are close.

\begin{prop}
\label{prop:vtcrit}
Fix $\tau_0 \in \R$. There exists a $\varepsilon>0$ depending on $\tau_0$ such that, for $|z-w|<\varepsilon$ and $\tau$ in a neighbourhood of $\tau_0$, there exists a critical point of $V_\tau(z,w)$ with respect to $\tau$ (which we denote by $\tau(z,w)$), depending holomorphically on $(z,\overline{w})$, such that its associated critical value is given by
\[ V_{\tau(z,w)}(z,w) = A(z,w), \]
where $A(z,w)$ is the polarization of $Q(z)$.
\begin{proof}
It follows directly from \eqref{eq:dervt} that the critical points of $V_{\tau}$ satisfy the equation
\begin{equation}
\label{eq:criteq}
\log \big(\phi_{\tau}(z)\overline{\phi_{\tau}(w)}\big) = 0.
\end{equation}
For $z=w$, \eqref{eq:criteq} becomes
\[ \vert \phi_{\tau}(z) \vert^2-1=0. \]
Hence, we can define the critical point $\tau(z,z)$ exactly as the point $\tau(z)$ defined in Corollary \ref{cor:qcrit}, i.e. as the unique $\tau$ such that $z \in \partial \mathcal{S}_{\tau}$. For any $(z,w) \in \mathcal{N} \times \mathcal{N}$ we can choose a branch cut and a corresponding $V_\tau^{\pm}$ such that the solutions of \eqref{eq:criteq} depend holomorphically on $(z,\overline{w})$
in a small neighborhood of that point. 
The implicit function theorem then allows us to define $\tau(z,w)$ on a neighbourhood of the diagonal, as the unique solution of \eqref{eq:criteq} closest to $\tau(z,z)$. \par 
We have that for any $z \in \calS_\tau^c$,
\[ V_{\tau(z)}(z,z) =\tau(z) \log | \phi_{\tau(z)}(z) |^2 + \frac12 \left( \mathcal{Q}_{\tau(z)}(z) + \overline{\mathcal{Q}_{\tau(z)}(z)} \right) = Q(z), \]
since $\Re \mathcal{Q}_{\tau(z)}(z) = Q(z)$. We know that $V_{\tau(z,w)}(z,w)$ is Hermitian-analytic in a neighbourhood of $(z,w)$, hence its diagonal values uniquely determine it by polarization. This concludes the proof.
\end{proof}
\end{prop}

In order to prove our integral approximation, we need one more preliminary result, which will also be useful later for studying the trial kernel itself.

\begin{prop}
\label{prop:zwfar}
Assume that $z,w \in \C$ are such that $\vert z - w \vert \geq \delta$ for some $\delta>0$ and that $\vert \tau(z) - \tau(w) \vert \leq \epsilon$, with $\epsilon >0$ sufficiently small. Then there exist a real interval $[\alpha,\beta]$, containing $\tau(z)$ and $\tau(w)$, and a constant $c>0$ such that 
\begin{equation}
\label{eq:imvc}
c \leq \left| \im \partial_\tau V_\tau^{\pm}(z,w) \right| \leq 2\pi - c
\end{equation}
for all $\tau \in [\alpha,\beta]$.
\begin{proof}
Once again, without loss of generality, we may work with the branch cut along the negative real line.

Applying Lemma \ref{lem:dervt}, we have that \eqref{eq:imvc} is equivalent to proving that
\[ c \leq \left| \operatorname{arg} \big(\phi_\tau(z) \overline{\phi_\tau(w)}\big) \right| \leq 2\pi - c. \]
We will prove the bounds above by using the properties of the conformal maps $\phi_\tau$. 
We can choose the interval $[\alpha,\beta]$ such that for any $\tau \in [\alpha,\beta]$ we have
\[ \max( |\tau(z)-\tau|, |\tau(w)-\tau|)< 2 \epsilon. \]
We fix $\tau \in [\alpha,\beta]$, let us denote by $\varphi$ and $\theta$ the arguments of $\phi_\tau(z)$ and $\phi_\tau(w)$, respectively. From the definition of the points $\tau(z)$, $\tau(w)$, we know that 
\[ \left| \phi_{\tau(z)}(z) \right|= \left| \phi_{\tau(w)}(w) \right| = 1. \]
Then a Taylor expansion in $\tau$ tells us that the modules of $\phi_\tau(z)$ and $\phi_\tau(w)$ are close to 1, or equivalently:
\begin{align}
\label{eq:phtzw}
\phi_\tau(z) = e^{i \varphi}(1+\mathcal{O}(\epsilon)) && \text{and} && \phi_\tau(w) = e^{i \theta}(1 + \mathcal{O}(\epsilon)).
\end{align}
Now let us consider the inverse function $\psi_\tau = \phi_\tau^{-1}$ on the unit disc. Since $\partial \calS_\tau$ is analytic, we have that $\psi_\tau$ is Lipschitz in a neighbourhood of $\T$, let us denote with $L$ its Lipschitz constant. We then have that
\[ \delta < | z- w | = \left| \psi_\tau(\phi_\tau(z)) - \psi_\tau(\phi_\tau(w)) \right| \leq L \left| \phi_\tau(z) - \phi_\tau(w) \right|. \]
It follows that
\[ \left| \phi_\tau(z) - \phi_\tau(w) \right| > \delta/L. \]
Using the approximation in \eqref{eq:phtzw}, we have that for $\epsilon$ sufficiently small
\[ \left| e^{i \varphi} - e^{i \theta} \right| > \delta/L. \]
Applying the trigonometric formula for the distance of two points on the circle, we have
\[ \delta/L < \left|e^{i \varphi} - e^{i \theta} \right| = 2 \left| \sin \frac{\varphi - \theta}{2} \right|, \]
hence
\[ \left| \sin \frac{\varphi - \theta}{2} \right| > \frac{\delta}{2L} \Longrightarrow \arcsin \frac{\delta}{2L}< \frac{|\varphi - \theta|}{2} < \pi - \arcsin \frac{\delta}{2L}. \]
It is enough to multiply everything by 2 and choose $c=2 \arcsin \frac{\delta}{2L}>0$ to conclude the proof.
\end{proof}
\end{prop}

We are now ready to prove our integral approximation of $L_{M,N}(z,w)$. In the following, $\chi(\tau)$ denotes the cut-off function defined in Remark \ref{rem:cut-off-localization}.

\begin{lem}
\label{lem:intsum}
Fix $(z,w) \in \mathcal{N} \times \mathcal{N}$ and assume $V_\tau(z,w)$ is holomorphic in a neighbourhood of $(z,w)$, by choosing the appropriate branch of the logarithm. Define 
\[ H_{M,N}(z,w) = N^{3/2} \int_\R \chi(\tau) e^{v_\tau(z)+\overline{v_\tau(w)}} e^{N \left(V_{\tau}(z,w)-\frac12(Q(z)+Q(w))\right)} d\tau. \]
Then we have
\[ \left| L_{M,N}(z,w) - H_{M,N}(z,w) \right| = \mathcal{O}(e^{-cn}) \]
locally uniformly in a neighbourhood of $(z,w)$.

\begin{proof}
The main tool in this proof is Poisson's summation formula. For a smooth function $f$, we have that
\[ \sum_{j \in \Z} f(j) = \sum_{k \in \Z} \widehat{f}(k) = \int_{-\infty}^{+\infty} f(t)dt + \sum_{k \neq 0} \widehat{f}(k), \]
where $\widehat{f}$ denotes the Fourier transform of $f$. Let us denote
\begin{gather*}
\mathfrak{v}_\tau(z,w) = v_\tau(z)+\overline{v_\tau(w)}, \\
\mathfrak{V}_\tau(z,w) = \frac12(Q(z) + Q(w)) - V_\tau(z,w). 
\end{gather*}

We apply Poisson's summation formula to $f(\tau) = \chi(\tau)e^{\mathfrak{v}_\tau(z,w)- N \mathfrak{V}_{\tau}(z,w)}$. Our objective is then to show that
\[ \sum_{k \neq 0} \int_\R \chi(\tau) e^{\mathfrak{v}_\tau(z,w)-N \mathfrak{V}_{\tau}(z,w)} e^{-2 \pi i N k \tau} d\tau = \mathcal{O}(e^{-cN}). \]
It is enough to show that
\begin{equation}
\label{eq:intconv}
\int_{\R} \chi(\tau)e^{\mathfrak{v}_\tau(z,w)- N \mathfrak{V}_{\tau}(z,w)} e^{-2 \pi i N k \tau} d\tau = \bigO \left( \frac{1}{k^2} e^{-cN} \right)
\end{equation}
for all $n \in \N$. \par 
Let us fix $k \neq 0$. Integrating by parts twice, we obtain
\begin{multline}
\label{eq:intbp}
\int_\R \chi(\tau) e^{\mathfrak{v}_\tau-N \mathfrak{V}_{\tau}} e^{-2 \pi i N k \tau} d\tau = \\
\frac{1}{\pi^2 k^2 N^2} \int_{\R} \chi(\tau) e^{\mathfrak{v}_\tau-N \mathfrak{V}_{\tau}} e^{-2 \pi i N k \tau} ((\partial_{\tau}(\mathfrak{v}_\tau-N \mathfrak{V}_{\tau}))^2+ \partial_{\tau}^2(\mathfrak{v}_\tau-N \mathfrak{V}_\tau)) d\tau.
\end{multline}
We remark that, since $v_\tau= \sum_{j=0}^{k_0} N^{-j} \widehat{v}_{j,\tau}$, the 
function $\mathfrak{v}_\tau(z,w)$ and any finite number of its derivatives remain 
uniformly bounded independently of $N$. It follows in particular that
\begin{equation*}
(\partial_{\tau}(\mathfrak{v}_\tau-N \mathfrak{V}_{\tau}))^2+ \partial_{\tau}^2(\mathfrak{v}_\tau-N \mathfrak{V}_{\tau}) = \mathcal{O}(N^2).
\end{equation*}
Since our objective is to prove \eqref{eq:intconv} using \eqref{eq:intbp}, it only remains to show that
\begin{equation}
\label{eq:fbi}
\int_\R \chi(\tau) e^{\mathfrak{v}_\tau(z,w)- N \mathfrak{V}_{\tau}(z,w)} e^{-2 \pi i k N \tau} d\tau
\end{equation}
is exponentially decaying locally uniformly in $z,w$ as $N \rightarrow \infty$ and for any $k \neq 0$. In order to do that, we consider the phase function
\[ \Phi_\tau(z,w) = \mathfrak{V}_{\tau}(z,w) + 2 \pi i k \tau \]
and analyse its real part; if it is positive and bounded away from $0$, then the integral is exponentially decaying. The functions $e^{\mathfrak{v}_\tau(z,w)}$ remain uniformly bounded and holomorphic, and therefore do not influence the rate of decay of
the integrals as $N \rightarrow \infty$. \par 
We next remark that
\begin{equation}
\label{eq:revq}
\re \Phi_\tau(z,w) = \re \mathfrak{V}_{\tau(z,w)} = \frac{1}{2} \big( (Q - \breve{Q}_\tau)(z) + (Q - \breve{Q}_\tau)(w) \big).
\end{equation}
Recall that $(Q-\breve{Q}_\tau)(z) \geq 0$ and $(Q-\breve{Q}_\tau(z))=0$ only for $\tau=\tau(z)$, where $\tau(z)$ denotes the critical point of the function $Q - \breve{Q}_\tau$, cf.~Corollary \ref{cor:qcrit}. We will distinguish three cases: first when $\tau(z)$ and $\tau(w)$ are far away from each other; then when $\tau(z)$ and $\tau(w)$ are close but $z$ and $w$ are far; and finally when $z$ and $w$ are close. 

\medskip

\noindent {\bf Case 1:}\, We assume $|\tau(z) - \tau(w)|> \sigma$ for some $\sigma>0$. 
We know that $Q - \breve{Q}_\tau$ dominates a fixed quadratic function, in the sense that 
there exist fixed $a(z),a(w)>0$ such that
\[ 2 \re \Phi_\tau(z,w) = (Q - \breve{Q}_\tau)(z) + (Q - \breve{Q}_\tau)(w) \geq a(z)(\tau - \tau(z))^2 + a(w)(\tau - \tau(w))^2. \]
We complete the square in the right-hand side, obtaining
\[ 2 \re \Phi_\tau(z,w) \geq (a(z) + a(w)) \left( \tau - \frac{a(z)\tau(z) + a(w) \tau(w)}{a(z) + a(w)} \right)^2 + \frac{a(z) a(w)}{a(z) + a(w)} (\tau(z) - \tau(w))^2. \]
We then get an estimate for \eqref{eq:fbi}:
\begin{multline*}
\int_\R \chi(\tau) e^{\mathfrak{v}_\tau(z,w)-N \Phi_{\tau}(z,w)} d\tau \leq \\
e^{-\frac{a(z) a(w)}{2(a(z) + a(w))} \sigma^2 N} \int_\R \chi(\tau) e^{\mathfrak{v}_\tau(z,w)} e^{-\frac{N}{2}(a(z) + a(w)) \left( \tau - \frac{a(z)\tau(z) + a(w) \tau(w)}{a(z) + a(w)} \right)^2} d\tau. 
\end{multline*}
It is readily verified that the integral in the right-hand side is a uniformly bounded quantity
for \(z\) and \(w\) in a fixed neighborhood of \(\mathcal{N}\), so 
we obtain the exponential decay of \eqref{eq:fbi}.

\medskip

\noindent {\bf Case 2.}\, Now we assume that $|\tau(z) - \tau(w)| \leq \varepsilon$ for some small $\varepsilon>0$ and that $|z-w| \geq \delta$ for some $\delta>0$. We can then apply Proposition \ref{prop:zwfar}, obtaining that there exists a constant $c>0$ such that
\[ c \leq \left| \im \partial_\tau \mathfrak{V}_\tau(z,w) \right| \leq 2\pi-c \]
for all $\tau$ in a real interval $[\alpha,\beta]$ containing $\tau(z)$ and $\tau(w)$. Since
\[ \im \partial_\tau \Phi_\tau(z,w) = \im \partial_\tau \mathfrak{V}_\tau(z,w) + 2 \pi k, \]
the inverse triangle inequality gives us
\[ \left| \im \partial_\tau \Phi_\tau(z,w) \right| \geq   2\pi |k| - |\im \partial_\tau \mathfrak{V}_\tau(z,w)|  \geq 2 \pi |k| - 2 \pi + c = c+2(|k|-1)\pi.\]
We denote $C= c+2(|k|-1)\pi$. Now we want to use a contour deformation argument to obtain the exponential decay. Specifically, we consider a holomorphic extension of $\Phi_\tau(z,w)$ to a complex neighbourhood $\mathcal{U}$ of $[\alpha,\beta]$ and denote by $\tau + i \eta$ the coordinates in the complex plane. Now, since $\Phi_{\tau + i \eta}(z,w)$ is holomorphic, we can apply the Cauchy-Riemann equations, obtaining that
\begin{equation}
\label{eq:deta}
\left| \re \partial_\eta \Phi_\tau(z,w) \right| \geq C 
\end{equation}
for every $\tau$ in the same real interval. Now we choose a contour deformation 
\[ \tau \mapsto \tau + i \psi(\tau) = \tau + i \operatorname{sgn}(\re \partial_\eta \Phi_\tau(z,w)) \varrho(\tau),\]
where $\varrho$ is a smooth function such that $\varrho \geq 0$, $\operatorname{supp} \varrho = ]\alpha,\beta[$ and $\tau + i \psi(\tau) \in \mathcal{U}$ for all $\tau \in [\alpha,\beta]$. We observe that $\re \partial_\eta \Phi_\tau$ doesn't change sign, since it is continuous and \eqref{eq:deta} holds. Now if we fix any $\tau$ in the interval, we can use a Taylor expansion to obtain
\[ \re \Phi_{\tau + i \eta}(z,w) = \re \Phi_\tau(z,w) + \eta \re \partial_\eta \Phi_\tau(z,w) + \mathcal{O}(\eta^2), \]
so if we take $\eta=\psi(\tau)$ we get
\[ \re \Phi_{\tau + i \psi(\tau)}(z,w) = \re \Phi_\tau(z,w) + \left| \re \partial_\eta \Phi_\tau(z,w) \right| \varrho(\tau) + \mathcal{O}(\varrho^2). \]
Then if we apply \eqref{eq:deta}, we can choose $\varrho$ small enough so that
\[ \re \Phi_{\tau + i \psi(\tau)}(z,w) \geq \re \Phi_\tau(z,w) + C \varrho(\tau). \]
Since $\re \Phi_\tau$ is bounded from $0$ around the extremes $\alpha$ and $\beta$ and $\varrho$ is bounded below in any interval strictly contained in $]\alpha,\beta[$, we have
\[ \re \Phi_{\tau + i \psi(\tau)}(z,w) \geq \re \Phi_\tau(z,w) + C \varrho(\tau) \geq C'>0 \]
for some constant $C'$. By Cauchy's integral theorem, we have the estimate
\[ \int_\alpha^\beta \chi(\tau) e^{\mathfrak{v}_\tau(z,w)} e^{-N \Phi_{\tau}(z,w)} d\tau \leq e^{-C' N} \int_\alpha^\beta \chi(\tau) e^{\mathfrak{v}_\tau(z,w)} d \tau = \mathcal{O}(e^{-C' N}).\]
For the integral on $\R \setminus [\alpha,\beta]$, $\tau$ is bounded away from the critical point of $\re \Phi_\tau(z,w)$, so we obtain the exponential decay of \eqref{eq:fbi}.

\medskip

\noindent {\bf Case 3.}\, We now assume that $|z-w| \leq \varepsilon$ for some small $\varepsilon>0$. As in the previous case, we consider the imaginary part of the derivative of the phase function and apply Lemma \ref{lem:dervt}, obtaining:
\[ \im \partial_\tau \Phi_\tau(z,w) = - \im \partial_\tau V_\tau(z,w) + 2 \pi k = 
-\operatorname{arg}(\phi_\tau(z)\overline{\phi_\tau(w)}) + 2 \pi k. \]
By hypothesis $(z,w)$ is away from the branch cut, since $V_\tau$ is holomorphic in a neighbourhood. Then, since $z$ and $w$ are close but bounded away from the branch cut, we also have that 
\[ \operatorname{arg}(\phi_\tau(z)) \overline{\phi_\tau(w)}) \]
is close to 0. It follows that $\im \partial_\tau \Phi_\tau(z,w)$ is bounded away from $0$ for all $k \neq 0$ and $\tau$ in a neighbourhood of the critical point of $\re \Phi_\tau(z,w)$. We can then repeat the same exact procedure as in Case 2, obtaining the exponential decay of \eqref{eq:fbi}.
\end{proof}
\end{lem}

We will next argue that, if $z$ and $w$ are far apart, the trial kernel is exponentially decaying. First of all we treat the case in which $\tau(z)$ and $\tau(w)$ (defined as in Corollary \ref{cor:qcrit}) are also far apart.

Specifically, if $\vert \tau(z) - \tau(w) \vert > \sigma$ for some $\sigma>0$, then $\Vert L_{M,N}(z,w) \Vert = \mathcal{O}(e^{-c N})$. This can be proven in exactly the same way as in Case 1 of the proof of Lemma \ref{lem:intsum}. We simply consider the integral approximation of our trial kernel:
\[ H_{M,N}(z,w) = N^{3/2} \int_\R \chi(\tau) e^{v_\tau(z)+\overline{v_\tau(w)}} e^{N \left( V_\tau(z,w)-\frac12(Q(z)+Q(w)) \right)} d\tau. \]
Then we consider
\[ \re (Q(z) + Q(w) - 2 V_{\tau}(z,w)) = (Q- \breve{Q}_\tau)(z) + (Q-\breve{Q}_\tau)(w). \]
The function $Q-\breve{Q}_\tau$ dominates a quadratic function; we can then complete the square and obtain
\begin{multline}
H_{M,N}(z,w) 
\leq N^{3/2} e^{-\frac{a(z) a(w)}{2(a(z) + a(w))} \sigma^2 N} \\
\times \int_\R \chi(\tau) e^{v_\tau(z) + \overline{v_\tau(w)}} e^{-\frac{N}{2}(a(z) + a(w)) \left( \tau - \frac{a(z)\tau(z) + a(w) \tau(w)}{a(z) + a(w)} \right)^2} d\tau. 
\end{multline}
We don't repeat the details here since it is exactly the same procedure as in the proof of Lemma \ref{lem:intsum}

\medskip

We can now formulate a result proving the exponential decay of the kernel in the case in which $z$ and $w$ are far apart, but $\tau(z)$ and $\tau(w)$ are close.

\begin{prop}
Assume that $\vert z - w \vert \geq \delta$ for some $\delta>0$ and that $\vert \tau(z) - \tau(w) \vert \leq \epsilon$ with $\epsilon=\mathcal{O}(\delta)$ sufficiently small. Then $L_{M,N}(z,w)=\mathcal{O}(e^{-c N})$.
\begin{proof}
We prove this result using the same non-stationary phase method which was used in Case 2 of the proof of Lemma \ref{lem:intsum}. Specifically, we want to deform a real interval, containing $\tau(z)$ and $\tau(w)$, into a contour where
\begin{equation}
\label{eq:revt}
\re V_\tau(z,w) - \frac12(Q(z) + Q(w))\leq -C <0.
\end{equation} 
The results of Proposition \ref{prop:zwfar} tell us that there exist a real interval $[\alpha,\beta]$, containing $\tau(z)$ and $\tau(w)$, and a constant $c>0$ such that
\[ \left| \im \partial_\tau V_\tau(z,w) \right| \geq c \]
for all $\tau \in [\alpha,\beta]$. We can then consider a holomorphic extension of $V_\tau(z,w)$ to a complex neighbourhood of $[\alpha,\beta]$, and use the Cauchy-Riemann equations to conclude that the vertical derivative of $\re \partial_\tau V_\tau(z,w)$ is also bounded from 0. We can then use this information to deform the interval $[\alpha,\beta]$ into a complex contour where \eqref{eq:revt} holds. This gives us the exponential decay. Once again, we don't repeat the details here since one can follow the same procedure as in the proof of Lemma \ref{lem:intsum}.
\end{proof}
\end{prop}

Finally, we use a steepest descent analysis to obtain an asymptotic expansion of the trial kernel in the case in which $z$ and $w$ are close, as follows.

\begin{prop}
\label{prop:zwexp}
Assume $z$ and $w$ belong to a $\epsilon_N$-neighbourhood of $\mathcal{S}_{\tau}^c$, with $\epsilon_N \rightarrow 0$, and that $\vert z-w \vert<\varepsilon$, for some $\varepsilon>0$ depending only on $Q$. There exist Hermitian analytic functions $b_j(z,w)$ such that
\begin{equation*}
L_{M,N}(z,w) = N e^{N \left( A(z,w) - \frac12(Q(z)+Q(w)) \right)} \left( b_0(z,w) + \dots + \frac{b_{\kappa-1}(z,w)}{N^{\kappa-1}}+ \mathcal{O}(N^{-\kappa}) \right).
\end{equation*}
\begin{proof}
Applying the results of Lemma \ref{lem:intsum}, we can consider the integral approximation of our trial kernel:
\[ H_{M,N}(z,w) = N^{3/2} \int_\R \chi(\tau) e^{v_\tau(z)+\overline{v_\tau(w)}} e^{N \left(V_\tau(z,w)- \frac12(Q(z)+Q(w)) \right)} d\tau. \]
Let us denote by $I_N(z,w)$ the integral in the equation above. As the functions involved are analytic, we want to modify the contour of integration into a \emph{steepest descent} contour $\Gamma$, constructed as follows. \par
We consider $\tau(z,w)$, the critical point of $V_{\tau}$ as in Proposition \ref{prop:vtcrit}. We can then construct a contour $\Gamma$ in a neighbourhood of $\tau(z,w)$ such that $\im V_\tau(z,w)$ is constant for $\tau \in \Gamma$. First of all, we want to prove that
\begin{equation}
\label{eq:d2vnot0}
\partial_\tau^2 V_{\tau(z,w)}(z,w) \neq 0.
\end{equation}
For $z=w$, we have $V_\tau(z,z) = \breve{Q}_\tau(z)$, so applying Lemma \ref{lem:dervt} and the properties of the Hele-Shaw flow we have
\[ \partial_\tau^2 V_\tau(z,z) = \partial_\tau^2 \breve{Q}_\tau(z) = \partial_\tau \log |\phi_\tau(z)|^2 = - \frac{|\phi_\tau'(z)|^2}{\Delta Q(z)}. \]
Since $\phi_\tau$ is a conformal map and $\Delta Q >0$, we have that 
$\partial_\tau^2 V_\tau$ is strictly negative on the diagonal, therefore by continuity it is negative in a neighbourhood of the diagonal, and this bound is uniform over compact subsets of \(\C\). By requiring $|z-w|< \varepsilon$ with $\varepsilon$ small enough, we can assume that \eqref{eq:d2vnot0} holds. Then we have for $\tau$ in a neighbourhood of $\tau(z,w)$
\[ V_\tau(z,w) - V_{\tau(z,w)}(z,w) = - (\tau - \tau(z,w))^2 a_\tau(z,w), \]
with $a_\tau(z,w)$ holomorphic in $\tau$. We observe that $a_\tau(z,w) = -\partial_\tau^2 V_\tau + \bigO(\tau-\tau(z,w))$, and $-\partial_\tau^2 V_\tau(z,z)$ is real and positive. It follows that, on the diagonal, the square root $\sqrt{a_\tau(z,w)}$ has a well-defined value (given by the positive branch), and the same holds in a neighbourhood of the diagonal around the critical point $\tau(z,w)$. We may then introduce a new variable by
\[ t= (\tau - \tau(z,w)) \sqrt{a_\tau(z,w)}, \]
where we choose the square root branch to be the continuation of the positive branch on the diagonal. From \eqref{eq:d2vnot0} we have that $\frac{dt}{d\tau}|_{\tau(z,w)} \neq 0$, hence the holomorphic implicit function theorem tells us that there exists a function $\iota(t)$ such that
\[  V_{\tau(z,w) + \iota(t)}(z,w) - V_{\tau(z,w)}(z,w) = -t^2 \]
for all $t$ in a neighbourhood of $0$. Our contour $\Gamma$ is obtained by taking real $t$, i.e.
\[ \Gamma = \{ \tau(z,w) + \iota(t): t \in (-\delta,\delta)\} \]
for some $\delta>0$. \par 
We can now define the contour deformation
\[ \Gamma':t \mapsto t + i \varsigma(t), \]
where $\varsigma(t) \in \C^\infty$ is a cut-off function such that $\varsigma \equiv \tau(z,w) + \iota(t)$ for $|t-\re \tau(z,w)| < \alpha/2$ and $\varsigma \equiv 0$ for $|t-\re \tau(z,w)|>\alpha$, for some small $\alpha>0$. Then the contribution for $\alpha/2 < |t - \re \tau(z,w)| <\alpha$ is negligible, since $\tau$ is bounded away from the critical point, while for the contribution from $|t-\re \tau(z,w)| < \alpha/2$ we can apply a Laplace expansion. We have the integral
\[ I_N(z,w) = e^{N \left(V_{\tau(z,w)}(z,w)- \frac12(Q(z)+Q(w)) \right)} \int_{\Gamma'} \chi(\tau) e^{N(V_{\tau} - V_{\tau(z,w)})(z,w)} e^{v_\tau(z)+\overline{v_\tau(w)}}d\tau. \]
Since $V_{\tau} - V_{\tau(z,w)}$ is real-valued on $\Gamma'$ for $|\re \tau -\re \tau(z,w)| < \alpha/2$, we apply the Laplace method (see for instance \cite{Erd}) and obtain $b_j$ such that
\[ I_N(z,w) = e^{N \left(V_{\tau(z,w)}(z,w)- \frac12(Q(z)+Q(w))\right)} 
\bigg[\sum_{j=0}^\kappa b_j(z,w) N^{-j+\frac{1}{2}} + \mathcal{O}(N^{-\kappa-\frac{1}{2}})\bigg]. \]
Since, by Proposition \ref{prop:vtcrit}, $V_{\tau(z,w)}(z,w)=A(z,w)$, it suffices to factor out $\sqrt{N}$ in the series above to conclude the sought result.
\end{proof}
\end{prop}

\section{Algorithmic aspects}
\label{s:algorithm}
In this section, we develop an algorithm which allows us to compute the coefficient functions 
$\widehat{v}_{j,\tau}$ in terms of potential theoretic quantities associated with 
the potential $Q(z)$. More specifically, we define
\[ h_\tau(z) = 2 \Re v_\tau(z); \]
then there exist bounded harmonic functions $\widehat{h}_{j,\tau}$ such that
\[ h_\tau(z) = \sum_{j=0}^{k_0} N^{-j} \widehat{h}_{j,\tau}. \]
Our algorithm computes the coefficients $\widehat{h}_{j,\tau}$. \par 
We will showcase the method by computing the first coefficient $\widehat{h}_{0,\tau}$ and then apply the same ideas to obtain all the coefficients in a recursive manner.
In Section~\ref{s:coeffs}, we explicitly derive the second coefficient 
$\widehat{h}_{1,\tau}$ for regular Hele-Shaw potentials. \par 
We start from the integral approximation of the diagonal restriction of the trial kernel
\begin{equation}
\label{eq:lnexp}
L_{M,N}(z,z) = N^{\frac{3}{2}} \int_\R \chi(\tau) e^{h_\tau(z)} e^{-N (Q- \breve{Q}_{\tau})(z)} d \tau 
+ \bigO(e^{-cN}),
\end{equation}
which holds for \(z\) in the neighborhood \(\mathcal{N}\) of
the boundary curves \(\partial\calS_\tau\) with \(\tau\in I\). 
Applying the Laplace method (see for instance \cite{Erd}) to the integral above around the critical point $\tau(z)$, we obtain that
\[ 
L_{M,N}(z,z) = N \sqrt{\frac{2 \pi}{\partial_\tau^2(Q-\breve{Q}_{\tau(z)})(z)}} e^{h_{\tau(z)}(z)} e^{-N(Q - \breve{Q}_{\tau(z)})(z)} + \bigO(1). 
\]
Recalling that $(Q-\breve{Q}_{\tau(z)})(z)=0$ and considering the expansion $h_\tau= \sum_j \widehat{h}_{j,\tau} N^{-j}$, we obtain
\[ 
L_{M,N}(z,z) =  N \sqrt{\frac{2 \pi}{\partial_\tau^2(Q-\breve{Q}_{\tau(z)})(z)}} e^{\widehat{h}_{0,\tau(z)}(z)} + \bigO(1). \]
Now we fix $\tau$ and consider $z \in \partial \calS_\tau$, i.e., 
so that $\tau =\tau(z)$. 
Matching the expression above with the expansion $K_{M,N}(z,z) = N\Delta Q(z) + \bigO(1)$ near \(\mathcal{N}\), 
we get
\[
\sqrt{\frac{2 \pi}{\partial_\tau^2(Q-\breve{Q}_{\tau})(z)}} e^{\widehat{h}_{0,\tau}(z)} 
= \Delta Q(z), 
\]
and hence
\[ 
\widehat{h}_{0,\tau}(z) 
= \frac{1}{2} \log \frac{\partial_\tau^2(Q-\breve{Q}_{\tau})(z)}{2 \pi}+\log\Delta Q(z). 
\]
Since \(\partial_\tau(Q-\breve{Q}_{\tau})=-\log|\phi_\tau|^2\), we get
from the properties of the weighted Laplacian growth that
\[
\partial_\tau^2(Q-\breve{Q}_{\tau})(z)\big\vert_{\partial\mathcal{S}_\tau}=
-\partial_\tau \log |\phi_\tau(z)|^2=\frac{|\phi_\tau'(z)|^2}{\Delta Q(z)},
\]
and from this we see that the choice of \(\widehat{h}_{0,\tau}\) 
is compatible with the a priori
condition from Proposition~\ref{prop:cond-h0}, i.e., 
\[
\widehat{h}_{0,\tau}(z)\big\vert_{\partial\mathcal{S}_\tau} 
= \log |\phi'_\tau(z)| + \frac{1}{2} \log \frac{\Delta Q(z)}{2 \pi}.
\]
This initially gives the value of $\widehat{h}_{0,\tau}$ on the boundary $\partial \calS_\tau$, but
since $\widehat{h}_{0,\tau}$ is bounded and harmonic in the exterior domain, we gather that
\[
\widehat{h}_{0,\tau}(z) =\log |\phi'_\tau(z)| 
+ \frac{1}{2} \mathbf{P}_{\C\setminus\mathcal{S}_\tau}\log \frac{\Delta Q(z)}{2 \pi}.
\]

In what follows, we use the same method of matching a Laplace expansion of the trial 
kernel to the known asymptotic expansion of $K_{M,N}(z,z)$ to obtain all the coefficients 
$\widehat{h}_{j,\tau}$.
More accurately, we give recursive formulas for computing the coefficients $\widehat{u}_{k,\tau}$, which are connected to $h_\tau$ through the relation
\begin{equation}
\label{eq:ehu}
e^{h_\tau(z)} = \sum_{k=0}^{\infty} n^{-k} \widehat{u}_{k,\tau}(z).
\end{equation}
For the formulation, we let \(B_j(z,z)\) be the diagonal restriction of the coefficients in the bulk asymptotics of the
Bergman kernel \(K_{M,N}(z,z)\), cf.~Claims~\ref{claim:full-asymp-exp} and \ref{claim:pol-approx-Bergmankernel}. 
\begin{lem}
\label{lem:algproof}
For $z\in\mathcal{N}$, denote by $\tau(z)$ the unique $\tau$ for which $z \in \partial \mathcal{S}_{\tau}$. 
Then both \((Q-\breve{Q}_\tau)(z)\) and \(u_{k,\tau}(z)\) are smooth in \(\tau\), with power series expansions
\begin{equation}
\label{eq:powser}
\begin{gathered}
(Q-\breve{Q}_{\tau})(z) = \sum_{m=0}^{\infty} a_m (\tau - \tau(z))^{m+2}, \\
\widehat{u}_{\ell,\tau} = \sum_{s=0}^{\infty} b_{m,\ell}(\tau-\tau(z))^m.
\end{gathered}
\end{equation}
The first coefficient $b_{0,0}$ is given by
\[ \widehat{u}_{0,\tau_0} = b_{0,0} = \sqrt{\frac{a_0}{\pi}}\Delta Q(z), \]
and the coefficients $\widehat{u}_{k,\tau}=b_{0,k}$ for $k \geq 1$ satisfy the following recursive relationship:
\begin{equation}
\label{eq:ukt}
b_{0,k} = \sqrt{\frac{a_0}{\pi}}B_j(z,z)
-\sum_{m=1}^k \frac{(2m-1)!!}{(2a_0)^m} \sum_{i=0}^{2m} b_{2m-i,k-m} \sum_{j=0}^i \binom{-m-\frac12}{j} \frac{\mathcal{C}_{i,j}(a_1, \dots, a_{i-j+1})}{a_0^j}
\end{equation}
with $\mathcal{C}_{i,j}$ denoting the partial ordinary Bell polynomials.
\end{lem}

\begin{rem}
The partial ordinary Bell polynomials are defined as the coefficient of $x^i$ in the formal expansion of $(A_1 x + \cdots + A_{i-j+1} x)^j$, see \cite{Bell}.
\end{rem}

The explicit link between $\widehat{u}_{k,\tau}$ and $\widehat{h}_{k,\tau}$ is given in the following calculation, which we will prove later.

\begin{prop}
\label{prop:uhkt}
Assume that the functions $\widehat{u}_{k,\tau}$ are such that the expansion \eqref{eq:ehu} holds. 
Then we have $\widehat{h}_{0,\tau} = \log \widehat{u}_{0,\tau}$ and for all $k \geq 1$
\begin{equation}
\label{eq:hkt}
\widehat{h}_{k,\tau} =e^{-\widehat{h}_{0,\tau}}\widehat{u}_{k,\tau} 
- \sum_{(i_1, \dots, i_{k-1}) \in I_k} \frac{1}{i_1! i_2! \cdots i_{k-1}!} \widehat{h}_{1,\tau}^{i_1} \widehat{h}_{2,\tau}^{i_2} \dots \widehat{h}_{k-1,\tau}^{i_{k-1}}
\end{equation}
where $I_1$ is the empty set and for $k\geq 2$
\[ 
I_k = \{ (i_1, \dots, i_{k-1}) \in \Z^{k-1}: i_1, \dots, i_{k-1} \geq 0 \text{ and } i_1 + 2 i_2 + \dots + (k-1)i_{k-1} = k\}.
\]
\end{prop}

Combining Lemma~\ref{lem:algproof} and Proposition~\ref{prop:uhkt}, we obtain a recursive algorithm
for determining all the coefficient functions. Indeed, the base case was already explained above, and gives
\[
\widehat{h}_{0,\tau}(z) =\log |\phi'_\tau(z)| 
+ \frac{1}{2} \mathbf{P}_{\C\setminus\mathcal{S}_\tau}\log \frac{\Delta Q(z)}{2 \pi}.
\]
Having determined \(\widehat{h}_{\ell,\tau}\) and \(\widehat{u}_{\ell,\tau}\) for \(\ell \le k-1\), we obtain
the restriction to \(\partial\mathcal{S}_\tau\) of \(\widehat{u}_{k,\tau}\) from the known data by Lemma~\ref{lem:algproof},
and then also \(\widehat{h}_{k,\tau}\) from \(\widehat{u}_{k,\tau}\) and the known data through Proposition~\ref{prop:uhkt}.
It is clear that this procedure preserves smoothness in \(\tau\).

\begin{example}
\label{ex:ht1}
We illustrate the procedure by computing the coefficient $\widehat{h}_{1,\tau}$ 
in terms of derivatives of $Q-\breve{Q}_\tau$ and $\widehat{h}_{0,\tau}$.  For the sake of simplicity, we omit the first term $\sqrt{\frac{a_0}{\pi}}B_1(z,z)$ from our computation. \par 
Let us denote $R_\tau(z) = (Q - \breve{Q}_\tau)(z)$. Then \eqref{eq:ukt} with $k=1$ gives us
\[ \widehat{u}_{1,\tau} = - \frac{1}{2 a_0} \left( b_{2,0} - \frac{3}{2} \frac{a_1 b_{1,0} + a_2 b_{0,0}}{a_0} + \frac{15 a_1^2 b_{0,0}}{8 a_0^2} \right). \]
Now we insert the values for $a_0 = \frac{1}{2} \partial_\tau^2 R_\tau$, $a_1 = \frac{1}{6} \partial_\tau^3 R_\tau$, $a_2 = \frac{1}{24} \partial_\tau^4 R_\tau$, $b_{0,0} = \widehat{u}_{0,\tau}$, $b_{1,0} = \partial_\tau \widehat{u}_{0,\tau}$, and $b_{2,0} = \frac{1}{2} \partial_\tau^2 \widehat{u}_{0,\tau}$. The result is
\begin{equation}
\label{eq:u1t}
\widehat{u}_{1,\tau} = - \frac{1}{\partial_\tau^2 R_\tau} \left( \frac{\partial_\tau^2 \widehat{u}_{0,\tau}}{2} - \frac{\partial_\tau \widehat{u}_{0,\tau} ~\partial_\tau^3 R_\tau}{2 \partial_\tau^2 R_\tau} - \frac{\widehat{u}_{0,\tau}~\partial_\tau^4 R_\tau}{8 \partial_\tau^2 R_\tau} + \frac{5 \widehat{u}_{0,\tau} (\partial_\tau^3 R_\tau)^2 }{24(\partial_\tau^2 R_\tau)^2} \right).
\end{equation}
From the expression above involving $\widehat{u}_{k,\tau}$, we want to obtain an expression involving $\widehat{h}_{k,\tau}$. In order to do that, we apply \eqref{eq:hkt} with $k=0,1$ and take derivatives:
\[
\begin{aligned}
\widehat{u}_{0,\tau} = e^{\widehat{h}_{0,\tau}}, & 
\qquad \widehat{u}_{1,\tau} = e^{\widehat{h}_{0,\tau}} \widehat{h}_{1,\tau} \\
\partial_\tau \widehat{u}_{0,\tau} = e^{\widehat{h}_{0,\tau}} \partial_\tau \widehat{h}_{0,\tau}, & \qquad 
\partial_\tau^2 \widehat{u}_{0,\tau} = e^{\widehat{h}_{0,\tau}} (\partial_\tau^2 \widehat{h}_{0,\tau} + (\partial_\tau \widehat{h}_{0,\tau})^2)
\end{aligned}
\]
We plug these computations in \eqref{eq:u1t}, obtaining our formula for the first coefficient:
\begin{equation}
\widehat{h}_{1,\tau}\big\vert_{\partial\mathcal{S}_\tau} 
= - \frac{1}{\partial_\tau^2 R_\tau} \left( \frac{\partial_\tau^2 \widehat{h}_{0,\tau} + (\partial_\tau \widehat{h}_{0,\tau})^2}{2} - \frac{\partial_\tau \widehat{h}_{0,\tau}~\partial_\tau^3 R_\tau }{2 \partial_\tau^2 R_\tau} - \frac{\partial_\tau^4 R_\tau}{8 \partial_\tau^2 R_\tau} + \frac{5(\partial_\tau^3 R_\tau)^2}{24(\partial_\tau^2 R_\tau)^2} \right).
\end{equation}
Since \(\widehat{h}_{1,\tau}\) is a bounded harmonic function in the exterior domain, it coincides
with the Poisson extension of the right-hand side. 
\end{example}

\subsection{Proofs}
\label{sec:proof}
In this Section we proceed to prove Proposition \ref{prop:uhkt} and Lemma \ref{lem:algproof}. \par 
As indicated earlier, we prove Lemma \ref{lem:algproof} by matching the asymptotic expansion $K_{M,N}(z,z)$ with a Laplace expansion of the integral in \eqref{eq:lnexp}.

\begin{proof}[Proof of Lemma \ref{lem:algproof}]
The main idea behind this proof is to apply Laplace's method to \eqref{eq:lnexp}, and to match the resulting
asymptotic expansion with the known expansion $K_{M,N}(z,z)$. 
To do this, we consider the expansion in \eqref{eq:ehu} and insert it into \eqref{eq:lnexp}. We get
\[
L_{n,N}(z,z) = N^{\frac{3}{2}} \sum_{j=0}^{k_0} N^{-j} \int_0^{\infty} \chi(\tau)\widehat{u}_{j,\tau}(z) e^{-N (Q-\breve{Q}_{\tau})(z)} d\tau + \bigO(N^{-k_0}). 
\]
We fix $z$ and expand each of the integrals
\begin{equation}
\label{eq:lapint}
\int_0^{\infty} \chi(\tau)\widehat{u}_{j,\tau}(z) e^{-n (Q-\breve{Q}_{\tau})(z)} d\tau
\end{equation}
using Laplace's method with the critical point $\tau(z)$ of $(Q-\breve{Q}_{\tau})(z)$. \par 
In the following we will use the results in \cite{Woj} to get explicit expressions for the coefficients in a Laplace expansion. Specifically, formula (2.8) of \cite{Woj} gives us the following explicit expansion from Laplace's method:
\begin{equation}
\label{eq:lapexp}
\int_0^\infty \chi(\tau) \widehat{u}_{k,\tau} e^{-N (Q-\breve{Q}_{\tau})(z)} d\tau 
= \sum_{m=0}^{k_0} \Gamma \left(m + \frac{1}{2} \right) \frac{c_{2m,k}}{N^{m+\frac{1}{2}}} + \bigO(N^{-k_0-\frac32}),
\end{equation}
where $c_{m,k}$ is obtained from formula (3.12) of \cite{Woj}:
\begin{equation}
\label{eq:cstar}
c^*_{m,k} = \sum_{i=0}^m B_{m-i,k} \sum_{j=0}^i \binom{-\frac{m+1}{2}}{j} \mathcal{C}_{i,j}(A_1,\dots,A_{i-j+1}),
\end{equation}
with the scalings from (3.2), (3.3) and (3.4) of \cite{Woj}:
\begin{equation}
\label{eq:scale}
\begin{gathered}
A_i = \frac{a_i}{a_0}, \qquad B_i = \frac{b_i}{b_0}, \\
\alpha_1 = \frac{1}{\sqrt{a_0}}, \qquad c_0 = \frac{b_0}{\sqrt{a_0}}, \qquad c^*_{m,k} = \frac{c_{m,k}}{\alpha_1^m c_0}.
\end{gathered}
\end{equation}
Inserting the scalings of \eqref{eq:scale} into \eqref{eq:cstar}, and using the fact that the Bell polynomials $\mathcal{C}_{i,j}(A_1, \dots, A_{i-j+1})$ are homogeneous of degree $j$, we get the following formula for $c_{m,k}$:
\begin{equation}
\label{eq:cmk}
c_{m,k} = \frac{1}{a_0^{\frac{m+1}{2}}} \sum_{i=0}^m b_{m-i,k} \sum_{j=0}^i \binom{-\frac{m+1}{2}}{j} \frac{1}{a_0^j} \mathcal{C}_{i,j}(a_1, \dots, a_{i-j+1}).
\end{equation}
Putting together \eqref{eq:lnexp} and \eqref{eq:lapexp}, we obtain
\[ \frac{1}{N} L_{M,N}(z,z) = \sum_{k+m\le k_0} N^{-k-m} \Gamma \left(m + \frac{1}{2} \right) c_{2m,k} + 
\bigO(N^{-k_0-1}), \]
which can be re-written as
\[ \frac{1}{N} L_{M,N}(z,z)= \sum_{k=0}^{k_0} \left( \sum_{m=0}^k \Gamma \left(m + \frac{1}{2} \right) c_{2m,k-m} \right) N^{-k} + \bigO(N^{-k_0-1}). \]

We can now compare this expansion with the known expansion of $\frac{1}{N} K_{M,N}(z,z)\sim \sum_j N^{-j}B_j(z,z)$, cf.~Claims~\ref{claim:full-asymp-exp} 
and \ref{claim:pol-approx-Bergmankernel}. 
By matching the coefficients of $N^{-k}$, we get the equations
\begin{equation*}
\Gamma \left( \frac{1}{2} \right) c_{0,0}(z)= B_0(z,z)=\Delta Q(z)
\end{equation*}
and
\begin{equation}
\label{eq:kcoeff}
\sum_{m=0}^k \Gamma \left(m + \frac{1}{2} \right) c_{2m,k-m}(z) = B_{j}(z,z)
\end{equation}
for all $k \geq 1$. Proceeding inductively, we can solve these equations and obtain a formula for $b_{0,k} = \widehat{u}_{k,\tau(z)}$. Applying \eqref{eq:scale}, we get
\[ c_{0,0}(z) = \frac{b_{0,0}(z)}{\sqrt{a_0(z)}}. \]
Matching this with
\[ c_{0,0}(z) = \frac{\Delta Q(z)}{\Gamma(1/2)} = \frac{\Delta Q(z)}{\sqrt{\pi}} \]
we get
\[
\widehat{u}_{0,\tau(z)} = b_{0,0}(z) = \sqrt{a_0(z)} c_{0,0}(z) = \sqrt{\frac{a_0(z)}{\pi}}\Delta Q(z),
\]
which coincides with our computations at the beginning of Section \ref{s:algorithm}, since $\widehat{u}_{0,\tau}= e^{\widehat{h}_{0,\tau}}$ and $a_0 = \frac{1}{2} \partial_\tau^2 (Q-\breve{Q}_\tau)$. \par 
Then, fix $k \geq 1$  and assume we computed $c_{m,j}$ for all $m \geq 0$ and $0\leq j \leq k-1$. From \eqref{eq:kcoeff} we have
\[ \Gamma \left( \frac12 \right) c_{0,k} + \sum_{m=1}^k \Gamma \left(m + \frac{1}{2} \right) c_{2m,k-m} = B_j(z,z), \]
hence
\begin{equation}
\label{eq:c0k}
c_{0,k} = \frac{B_j(z,z)}{\Gamma(\frac12)}- \sum_{m=1}^k \frac{\Gamma(m+\frac{1}{2})}{\Gamma(\frac{1}{2})} c_{2m,k-m} = 
\frac{B_j(z,z)}{\Gamma(\frac12)}- \sum_{m=1}^k \frac{(2m-1)!!}{2^m} c_{2m,k-m}.
\end{equation}
Putting together \eqref{eq:c0k} and \eqref{eq:cmk} we get
\[ c_{0,k} = \frac{B_j(z,z)}{\sqrt{\pi}} - \sum_{m=1}^k \frac{(2m-1)!!}{2^m a_0^{m+\frac12}} \sum_{i=0}^{2m} b_{2m-i,k-m} \sum_{j=0}^i \binom{-\left(m+\frac12 \right)}{j} \frac{\mathcal{C}_{i,j}(a_1, \dots, a_{i-j+1})}{a_0^j}. \]
Finally, we apply once again \eqref{eq:scale} to obtain
\[ c_{0,k} = \frac{b_{0,k}}{\sqrt{a_0}} \Longrightarrow b_{0,k} = \sqrt{a_0} c_{0,k}, \]
and formula \eqref{eq:ukt} readily follows. 
\end{proof}

The last result we need to complete the proof of the algorithm is the connection between the coefficients $\widehat{h}_{k,\tau}$ and $\widehat{u}_{k,\tau}$.

\begin{proof}[Proof of Prop. \ref{prop:uhkt}]
For the sake of simplicity, in this proof we will drop the index $\tau$ as it is not relevant for what we want to prove. We have
\begin{multline*}
 e^{h} = e^{\widehat{h}_0 + n^{-1} \widehat{h}_1 + n^{-2} \widehat{h}_2 + \dots } =  e^{\widehat{h}_0} e^{n^{-1} \widehat{h}_1 + n^{-2} \widehat{h}_2 + \dots } = \\
e^{\widehat{h}_0} \sum_{j=0}^{\infty} \frac{1}{j!} (n^{-1} \widehat{h}_1 + n^{-2} \widehat{h}_2 + \dots )^j.
\end{multline*}
To obtain an expression for $\widehat{u}_k$ in terms of the $\widehat{h}_k$'s, we have to compute the coefficient of $n^{-k}$ in the series above. For $k=1$ this coefficient is obviously just $\widehat{h}_1$. If we fix $k \geq 2 $, to compute the coefficient it is sufficient to consider a truncation of the series:
\[ n^{-k} \widehat{h}_k + \sum_{j=2}^{k} \frac{1}{j!} (n^{-1} \widehat{h}_1 + n^{-2} \widehat{h}_2 + \dots + n^{-k+1} \widehat{h}_{k-1})^j, \]
since higher indices will result in a degree higher than $k$. At this point, we expand the powers using the multinomial formula, obtaining
\[ n^{-k} \widehat{h}_k + \sum_{j=2}^{k} \frac{1}{j!} \sum_{\substack{i_1 + i_2 + \dots + i_{k-1} = j \\ i_1, i_2, \dots, i_{k-1} \geq 0}} \frac{j!}{i_1! i_2! \cdots i_{k-1}!} \prod_{t=1}^{k-1} n^{-t i_t} \widehat{h}_t^{i_t}, \]
which can be rewritten as
\[ n^{-k} \widehat{h}_k + \sum_{\substack{2 \leq i_1 + i_2 + \dots + i_{k-1} \leq k \\ i_1, i_2, \dots, i_{k-1} \geq 0}} \frac{1}{i_1! i_2! \cdots i_{k-1}!} \prod_{t=1}^{k-1} n^{-t i_t} \widehat{h}_t^{i_t}. \]

Our coefficient $\widehat{u}_k$ is given by the terms which are multiplied by $n^{-k}$ in the expression above. These are exactly the terms with indices such that $\prod_{t=1}^{k-1} n^{-t i_t} = n^{-k}$, or equivalently $i_1 + 2 i_2 + \dots + (k-1) i_{k-1} = k$. We then obtain the explicit expression
\begin{equation*}
\widehat{u}_k =e^{\widehat{h}_0} \left( \widehat{h}_k + \sum_{(i_1, \dots, i_{k-1}) \in I_k} \frac{1}{i_1! i_2! \cdots i_{k-1}!} \widehat{h}_1^{i_1} \widehat{h}_2^{i_2} \dots \widehat{h}_{k-1}^{i_{k-1}} \right)
\end{equation*}
where 
\[ I_k = \{ (i_1, \dots, i_{k-1}) \in \Z^{k-1}: i_1, i_2, \dots, i_{k-1} \geq 0 \text{ and } i_1 + 2 i_2 + \dots + (k-1)i_{k-1} = k\}, \]
and the proof is complete.
\end{proof}

With this last result, we have completed the description of the algorithm. We remark that one
can easily imagine a more sophisticated algorithmic inversion of the matching \(L_{M,N}(z,w)\sim K_{M,N}(z,w)\),
but we leave any such attempts to future work.

\section{A two-term expansion of leading coefficients}
\label{s:coeffs}
\noindent In this section, we explore how the algorithm presented above can be used
to derive explicit asymptotics of the orthogonal
polynomials \(P_{n,N}\) and their leading coefficients \(\gamma_{n,N}\). 
This section will exclusively concern the so-called Hele-Shaw potentials, i.e.~those with 
\(\Delta Q\equiv 1\) in a neighborhood of the droplet. Likely, the calculations can be adapted 
to a general strictly subharmonic and real-analytic
potential, but this would require additional work.

The starting point is the general asymptotic 
expansion obtained above in Section~\ref{s:algorithm}, which reads
\begin{equation}
\label{eq:OP-asymp}
|P_{n,N}(z)|^2 e^{-NQ(z)}=N^{\frac12}e^{\widehat{h}_{0,\tau}(z) 
+ \frac{1}{N}\widehat{h}_{1,\tau}(z)-N R_\tau(z)}\big(1+O\big(1/N^2\big)\big),
\end{equation}
where \(\widehat h_{j,\tau}\) are bounded harmonic coefficient functions defined in a neighborhood of \(\overline{\mathcal{S}_{\tau}^c}\).
The algorithm gives the explicit formula
\begin{equation}
\label{eq:h0-explicit}
\widehat{h}_{0,\tau}\big\vert_{\partial\mathcal{S}_\tau}
=\log|\phi'_\tau(z)| + \frac12\mathbb{P}_{\C\setminus\mathcal{S}_\tau}
\Big[\log\frac{\Delta Q(z)}{2\pi}\Big]
\end{equation}
for the dominant coefficient function, as well as the recursion
\begin{equation}
\label{eq:h1-implicit}
\widehat h_{1,\tau}=\frac{1}{2\Delta Q(z)}\Delta\log\Delta Q(z) 
- \mathcal{A}_{1,\tau}(z),\qquad z\in\partial\mathcal{S}_\tau,
\end{equation}
for the subleading correction. 
Here, \(\mathcal{A}_{1,\tau}\) is the rather daunting quantity computed in Example \ref{ex:ht1}:
\begin{equation}
\label{eq:L1}
\mathcal A_{1,\tau}(z) 
=\frac{\partial_t^2\widehat h_{0,t}(z)+\big(\partial_t\widehat h_{0,t}(z)\big)^2}
{2\partial_t^2R_t(z)}
-\frac{\partial_t\widehat h_{0,t}(z)\partial_t^3R_t(z)}{2\big(\partial_t^2R_t(z)\big)^2}
-\frac{\partial_t^4R_t(z)}{8(\partial_t^2R_t(z))^2}
+ \frac{5\big(\partial_t^3R_t(z)\big)^2}{24(\partial_t^2R_t(z))^3}\Bigg|_{t=\tau}
\end{equation}

In this section, we show how to calculate the remaining coefficient \(\widehat{h}_{1,\tau}\) explicitly for an off-critical 
Hele-Shaw potential \(Q\) whose \(\tau\)-droplet is a Jordan domain with analytic boundary \(\Gamma_\tau=\partial\mathcal{S}_\tau\), thereby obtaining Theorem~\ref{thm:2-term-main}.  
We denote by \({\bf n}(z)\) and \({\bf t}(z)\) the outward unit normal and the positively oriented tangent vector fields, respectively,
to the unique curve \(\Gamma_\tau=\partial\mathcal{S}_\tau\) containing the point \(z\). 
In terms of the exterior conformal maps \(\phi_\tau\) these are given by
\begin{equation}
\label{eq:normal}
{\bf n}(z)=\frac{\phi_\tau(z)\overline{\phi'(z)}}{|\phi'(z)|},\qquad {\bf t}(z)=i{\bf n}(z),\qquad z\in\Gamma_\tau,
\end{equation}
see \cite{BYY}*{Eq.~(3.1)}.
Recall that \(\partial_s\) denotes differentiation with respect to arc-length, given by
\[
\partial_s f(z)=\nabla f(z)\cdot {\bf t}(z)
\]
and that \(\kappa(z)\) denotes the (signed) curvature of the boundary \(\Gamma_{\tau}\) passing through \(z\), defined by any of the relations
\begin{equation}
\label{eq:curvature-id}
\partial_{s} {\bf t}(z)=-\kappa(z){\bf n}(z),\qquad 
\partial_{s} {\bf n}(z)=\kappa(z){\bf t}(z).
\end{equation}
An explicit computation reveals that (\cite{BYY}*{Eq.~(3.3)})
\[
\kappa(z)=|\phi'_\tau(z)|\re\Big(1-\frac{\phi_\tau(z)\phi''_\tau(z)}{(\phi'_\tau(z))^2}\Big),\qquad z\in\Gamma_\tau.
\]
We recall that \(\omega_{\infty,\tau}\) denotes the harmonic
measure from infinity in the exterior domain \(\C\setminus\mathcal{S}_\tau\).

We now turn to the proof of Theorem~\ref{thm:2-term-main}.
The proof is quite lengthy, but it is conceptually 
simple and may contain some interesting ingredients. 

\subsection{Geometric preliminaries}

We fix a regular droplet boundary \(\Gamma_\tau=\partial\mathcal{S}_\tau\).
If \(w\in\Gamma_\tau\), we let \(z_t=z_{t,w}\) be the unique solution to the ODE
\[
\partial_t z_t=\frac{|\phi'_t(z_t)|}{2}{\bf n}(z_t),	
\]
where we recall that \({\bf n}\) is the outward normal field associated with the Hele-Shaw flow
\(\partial \Gamma_t\). Since \(|\phi'_t|/2\) coincides with 
the normal velocity for the Hele-Shaw flow \((\Gamma_t)_t\),
one can think of \(t\mapsto z_{t,w}\) as a trajectory \enquote{along} this flow.
Existence and regularity of \(z_t\) follows from standard ODE theory, 
and it is readily seen that the Hele-Shaw flow dynamics 
ensure that we have \(z_t\in\Gamma_t\)\footnote{Indeed,
an application of the chain rule gives that
\[
\partial_t |\phi_t(z_t)|^2=\partial_t \phi_t(z_t)\overline{\phi_t(z_t)} 
=2\re \big\{\overline{\phi_t(z_t)}\big(\partial_t\phi_t(z_t) 
+ \phi'_t(z)\partial_t{z_t}\big)\big\}.
\]
The normal \({\bf n}(z)\) is given by \(\phi_t(z)\overline{\phi'_t(z)}/|\phi'(z)|\),
and hence the defining equation for \(z_t\) gives that 
\(2\re (\overline{\phi_t(z)}\phi_t'(z)\partial_t{z}_t)=|\phi'_t(z)|^2\).
On the other hand, transfering the Polubarinova--Galin equation from the inverse
\(\phi_t^{-1}\) to \(\phi_t\) itself, one obtains
\[
2\re(\overline{\phi_t(z)}\partial_t\phi_t(z))=-|\phi'_t(z)|^2.
\]
Inserting the last two displayed equations into the first yields 
that \(|\phi_t(z_t)|^2\) is constant and hence equal to 1, from which the claim follows.}.
This holds provided that \(|t-\tau|\) is small enough that the Hele-Shaw flow admits a classical non-degenerate
solution from time \(\tau\) to \(t\). 

Oftentimes it will be convenient to express variables in coordinates around a fixed curve \(\Gamma_\tau\),
which we do by putting
\[
z=z_\tau(X,s)=\gamma_\tau(s) + X {\bf n}(\gamma_\tau(s)),
\]
where \(\gamma_\tau\) denotes an arc-length parametrization of \(\Gamma_\tau\). 
We first record one basic geometric fact about the Laplacian in these coordinates.

\begin{prop}
\label{prop:Lap}
With the above conventions and with \(F_\tau(X,s)=f(z_\tau(X,s))\), we have
\begin{align}
\Delta f(\gamma_\tau(s)) &=\partial_{X}^2 F_\tau(X,s) + \kappa(\gamma_\tau(s))\partial_{X} F_\tau(X,s) + \partial_{s}^2 F_\tau(X,s)\big\vert_{X=0}
\\ &=\partial_{{\bf n}}^2 f(z) + \kappa (z)\partial_{{\bf n}} f(z) + \partial_{s}^2 f(z)\big\vert_{z=\gamma_\tau(s)}.
\end{align}
\end{prop}

\begin{proof}
For this proof, we suppress the subscript \(\tau\), and let all 
subindices denote derivatives with respect to the indicated variables. 

Since the normal component depends trivially on \(X\), we immediately find that
\[
F_X(0,s)=\partial_{\bf n}f(\gamma(s))
\]
and
\[
F_{XX}(0,s)={\bf n}^T D^2 f(\gamma(s)){\bf n}=f_{{\bf nn}}(\gamma(s)).
\]

Next, we calculate \(s\)-derivatives. From the above curvature identities
and \(\gamma'(s)={\bf t}(s)\), we have
\[
\begin{aligned}
\partial_s z(X,s)&=\gamma'(s) + X \partial_s {\bf n}(\gamma(s)) \\
&= {\bf t}(\gamma(s)) + X \partial_s {\bf n}(\gamma(s)) \\
&= (1+\kappa(\gamma(s)) X){\bf t}(\gamma(s)).
\end{aligned}
\]
Thus,
\[
F_{s}=(1+\kappa\, X)\, \nabla f(z(X,s)) \cdot {\bf t}.
\]
Differentiating this again, we obtain
\[
\begin{aligned}
F_{ss}&=
X\partial_s \kappa\, \nabla f(z(X,s)) \cdot {\bf t}(s) + 
(1+\kappa \,X)\partial_s (\nabla f(z(X,s)))\cdot {\bf t}
+(1+\kappa \,X)\,\nabla f(z(X,s))\cdot \partial_s {\bf t}
\\ &=X\partial_s \kappa\, \nabla f(z(X,s)) \cdot {\bf t} 
+(1+\kappa\, X)^2 {\bf t}^T D^2 f(z(X,s)) {\bf t} 
-(1+\kappa\, X)\kappa\, \nabla f(z(X,s)) \cdot {\bf n}.
\end{aligned}
\]
In the last step, we used
\[
\partial_s (\nabla f(z(X,s)))=D^2 f(z(X,s))\,\partial_s z(X,s)
=(1+\kappa X)D^2 f(z(X,s))\,{\bf t}.
\]
Evaluating at \(X=0\), we find
\[
F_{ss}(0,s)={\bf t}^T D^2 f(\gamma(s)){\bf t}-\kappa\, \partial_{\bf n}f(\gamma(s)).
\]
Since \(F_X(0,s)=\partial_{\bf n}f(\gamma(s))\),
it follows that
\[
{\bf t}^T D^2 f(\gamma(s)){\bf t}=F_{ss}(0,s)+\kappa F_X(0,s).
\]
Finally, since \({\bf t}\) and \({\bf n}\) form an orthonormal basis,
\[
\Delta f(\gamma(s))={\bf t}^T D^2 f(\gamma(s)){\bf t}+{\bf n}^T D^2 f(\gamma(s)){\bf n},
\]
and hence
\[
\Delta f(\gamma(s))=F_{XX}(0,s)+\kappa F_X(0,s)+F_{ss}(0,s).\qedhere
\]
\end{proof}

\subsection{Calculus of along a smooth foliation}
We begin by recording the time derivatives of the normal and tangent vector fields \({\bf n}(z)\) and \({\bf t}(z)\) along the normal trajectories.

\begin{prop}
\label{prop:change-normal-tangent}
Fix \(w\in\Gamma_\tau\) and a trajectory \(z_t=z_{t,w}\). Then we have
\[
\frac{d}{dt}{\bf t}(z_t)\Big\vert_{t=\tau}
=\frac{\partial_s |\phi_\tau'(w)|}{2}{\bf n}(w)
\]
and 
\[
\frac{d}{dt}{\bf n}(z_t)\Big\vert_{t=\tau}
=-\frac{\partial_s |\phi_\tau'(w)|}{2}{\bf t}(w)
\]
\end{prop}

\begin{proof}
Fix a parameter \(\tau\) and consider for each \(v\)
the trajectory \(z(t,v)=z_{t,\gamma(v)}\) emanating from
\(\gamma(v)=\gamma_\tau(v)\in \Gamma_\tau\). This
supplies a parametrization of the region nearby \(\Gamma_\tau\) which is compatible with
the flow: for \(|t-\tau|\) small,
\[
z(t,v)\in \Gamma_t.
\]
For each fixed \(t\), the vector \(z_v(t,v)\) is therefore tangent to
\(\Gamma_t\), and hence
\[
{\bf t}(z(t,v))=\frac{\partial_v z(t,v)}{|\partial_v z(t,v)|}.
\]
Thus, we have expressed the tangent in terms of quantities with known evolution equations.

To access information about the right-hand side, we begin by differentiating
the evolution equation for \(z(t,v)\) with respect to \(v\).
To this end, denote by \(\nu(z)\) the normal velocity of the flow, so that
\[
\partial_t z=\nu\,{\bf n}.
\]
Since \(\partial_v z=|\partial_v z|\,{\bf t}\),
differentiation with respect to \(v\) along \(\Gamma_t\) is related to arc-length
differentiation by
\[
\partial_v=|\partial_v z|\,\partial_s.
\]
Differentiating the evolution equation with respect to \(v\), we therefore find that
\[
\begin{aligned}
\partial_{vt}^2 z
&=\partial_v(\nu\,{\bf n})\\
&=|\partial_v z|(\partial_s\nu)\,{\bf n}
+|\partial_v z|\nu\,\partial_s{\bf n}\\
&=|\partial_v z|(\partial_s\nu)\,{\bf n}
+|\partial_v z|\kappa\nu\,{\bf t},
\end{aligned}
\]
where the last step follows from the curvature identity \eqref{eq:curvature-id}.

We now differentiate the identity
\[
{\bf t}(z(t,v)) =\frac{\partial_v z(t,v)}{|\partial_vz(t,v)|}
\]
with respect to \(t\). First, note that
\[
\partial_t|\partial_v z|=\frac{\partial_v z\cdot \partial^2_{vt}z} {|\partial_v z|}.
\]
Using \(\partial_v z=|\partial_v z|{\bf t}\) and the formula for \(\partial^2_{vt} z\) above, we obtain
\[
\partial_t|\partial_v z|
=
|\partial_v z|\kappa\nu.
\]
Consequently,
\[
\begin{aligned}
\frac{d}{dt}{\bf t}(z(t,v))
&=\frac{\partial^2_{vt} z}{|\partial_v z|}-\frac{\partial_v z}{|\partial_v z|^2}\,\partial_t|\partial_v z|\\
&=(\partial_s\nu)\,{\bf n}+\kappa\nu\,{\bf t}-\kappa\nu\,{\bf t}\\
&=(\partial_s\nu)\,{\bf n}.
\end{aligned}
\]
Inserting the formula for the normal velocity of the Hele-Shaw flow,
it follows that
\[
\frac{d}{dt}{\bf t}(z(t,v))=\frac{1}{2}\partial_s|\phi_t'(z(t,v))|\,{\bf n}(z(t,v))
\]
as claimed.

Finally, for the second assertion of the lemma, 
it suffices to note that \({\bf n}=-i{\bf t}\),
and hence we also obtain that
\[
\frac{d}{dt}{\bf n}(z(t,v))=-\frac{1}{2}\partial_s|\phi_t'(z(t,v))|\,{\bf t}(z(t,v)).
\qedhere 
\]
\end{proof}

If \(F_t\) is a smooth family of functions defined 
in an annular region containing the relevant curves 
\(\Gamma_t\), then the chain rule gives
\begin{equation}
\label{eq:chain-rule-moving-curve}
\frac{d}{dt}F_t(z_t)
=(\partial_tF_t)(z_t)
+\frac{|\phi_t'(z_t)|}{2}\partial_{{\bf n}}F_t(z_t).
\end{equation}
This identity should be understood as follows: 
the expression on the left amounts to 
differentiating \(F_t\) along the normal trajectory \(z_t\), 
while the first term on the right-hand side amounts to
differentiating \(F_t\) with respect to \(t\) at a fixed point in the plane, 
and only then we restrict the resulting function to \(\Gamma_t\).
Equivalently, \eqref{eq:chain-rule-moving-curve} states that 
for \(w\in\Gamma_\tau\),
\[
\frac{d}{dt}F_t(z_{t,w})\Big\vert_{t=\tau}
=\partial_\tau F_\tau(w) + \frac{|\phi_\tau'(w)|}{2}\partial_{\bf n}F_\tau(w).
\]

In what follows, we use the notation \(\Lambda_t(F)\) for the normal derivative 
of the Poisson extension \(\mathbf{P}_{\C\setminus \mathcal{S}_t}{F}\)
of a function \(F\) on the curve
\(\Gamma_t\), i.e., the Dirichlet-to-Neumann operator. 

\begin{lem}
Let \(F_t\) be a smooth family of 
harmonic functions in the exterior domains, 
and assume that \(\partial_t F_t\) are bounded near infinity. 
Then, along any trajectory \(z_{t}\),
\[
\frac{d}{dt}\partial_{{\bf n}}F_t(z_t)
=\Lambda_t\big(\partial_\tau F_t\big|_{\Gamma_\tau}\big)
-\frac{|\phi_t'|}{2}\partial_s^2 F_t-\frac{\kappa|\phi_t'|}{2}\partial_{{\bf n}}F_t
-\frac{\partial_s|\phi_t'|}{2}\partial_s F_t.
\]
\end{lem}

Here and below, the right-hand side should be understood 
to be evaluated at the point \(z=z_t\).

\begin{proof}
We differentiate the function
\[
\partial_{{\bf n}}F_t(z_t)
={\bf n}(z_t)\cdot \nabla F_t(z_t)
\]
in \(t\) using the chain rule,
\begin{equation}
\label{eq:diff-normderiv-F}
\frac{d}{dt}\partial_{{\bf n}}F_t(z_t)=\partial_{{\bf n}}\partial_tF_t(z_t)
+\frac{|\phi_t'(z_t)|}{2}\partial_{{\bf n}}^2F_t(z_t)
+\frac{d}{dt}{\bf n}(z_t)\cdot\nabla F_t(z_t).
\end{equation}
The first term on the right-hand side is the normal derivative of the bounded harmonic function \(\partial_t F_t\), and hence
\[
\partial_{{\bf n}}\partial_tF_t=\Lambda_t\big(\partial_t F_t\big|_{\Gamma_t}\big)
\qquad\text{on }\Gamma_t.
\]

For the second term in \eqref{eq:diff-normderiv-F}, we use the formula from Proposition~\ref{prop:Lap}
for the Laplacian in normal coordinates. Since \(F_t\) is harmonic,
\[
0=4\Delta F_t=\partial_{{\bf n}}^2F_t
+\kappa\,\partial_{{\bf n}}F_t
+\partial_s^2 F_t \qquad\text{on }\Gamma_t,
\]
and thus
\[
\partial_{{\bf n}}^2F_t=-\kappa\,\partial_{{\bf n}}F_t-\partial_s^2 F_t.
\]

Considering the third term in \eqref{eq:diff-normderiv-F}, 
we know from Proposition~\ref{prop:change-normal-tangent} that under a normal displacement of \(\Gamma_t\) 
with speed \(|\phi_t'|/2\), the normal changes tangentially:
\[
\frac{d}{dt}{\bf n}(z_t)=-\frac{\partial_s|\phi_t'|}{2}{\bf t}(z_t).
\]
Since, on \(\Gamma_t\),
\[
\nabla F_t=\partial_{{\bf n}}F_t\,{\bf n}+\partial_sF_t{\bf t},
\]
we get
\[
\frac{d}{dt}{\bf n}(z_t)\cdot\nabla F_t(z_t)
=-\frac{\partial_s|\phi_t'|}{2}\partial_s F_t.
\]
Combining the three identities proves the formula.
\end{proof}

We record a further few technical computations of time derivatives.

\begin{lem}
\label{lem:deriv-pot-theory}
Along any trajectory \(z_{t,w}\) with \(w\in\Gamma_\tau\),
\[
\frac{d}{dt}|\phi_t'(z_t)|\Big\vert_{t=\tau}
=-\frac12\Lambda_\tau\big(|\phi_\tau'|^2\big)(w)
-\frac12\kappa(w)|\phi_\tau'(w)|^2.
\]
Moreover,
\[
\frac{d}{dt}\kappa(z_t)\Big\vert_{t=\tau}
=-\frac12\partial_s^2|\phi_t'(w)|-\frac12\kappa^2(w)|\phi_t'(w)|,
\]
and
\begin{multline}
\frac{d}{dt}\Lambda_t\big(|\phi_t'|^2\big)(z_t)\Big\vert_{t=\tau} =
\Lambda_t\big(-\tfrac32|\phi_t'|\Lambda_t(|\phi_t'|^2)-\kappa|\phi_t'|^3\big)(w) \\
-2|\phi_t'(w)|\big(\partial_s|\phi_t'(w)|\big)^2
-|\phi_t'(w)|^2\partial_s^2|\phi_t'(w)|-\frac12\kappa|\phi_t'(w)|\Lambda_t(|\phi_t'|^2)(w).
\end{multline}
\end{lem}

\begin{proof}
We first prove the identity for the derivative of \(|\phi_t'|\). On \(\Gamma_t\),
we have that \(\log|\phi_t|=0\) and the normal derivative satisfies
\[
\partial_{{\bf n}}\log|\phi_t|=|\phi_t'|.
\]
Differentiating the first identity along the flow \((z_t)_t\) gives
\[
0=\frac{d}{dt}\log|\phi_t(z_t)|
=(\partial_t\log|\phi_t|)(z_t)
+\frac{|\phi_t'(z_t)|}{2}\partial_{{\bf n}}\log|\phi_t|(z_t).
\]
Hence, after restricting to \(\Gamma_t\), we arrive at
\[
\partial_t\log|\phi_t|=-\frac12|\phi_t'|^2.
\]
We now apply the previous lemma with \(F_t=\log|\phi_t|\). Since \(\log|\phi_t|\) vanishes along the boundary, 
its tangential derivative vanishes identically. Therefore
\[
\begin{aligned}
\frac{d}{dt}|\phi_t'(z_t)|
&=\frac{d}{dt}\partial_{{\bf n}}\log|\phi_t|(z_t) \\
&=\Lambda_t\Big(-\frac12|\phi_t'|^2\Big)
-\frac{\kappa\,|\phi_t'|}{2}\partial_{{\bf n}}\log|\phi_t| \\
&=-\frac12\Lambda_t\big(|\phi_t'|^2\big)
-\frac12\kappa\, |\phi_t'|^2.
\end{aligned}
\]

We next turn to the curvature identity, which will involve computing 
mixed derivatives of the normal vector ${\bf n}$.
Using the identities \eqref{eq:curvature-id} and 
Proposition~\ref{prop:change-normal-tangent}, we obtain
\begin{equation}
\label{eq:dst}
\partial_s \Big(\frac{d}{dt} {\bf n}(z_t)\Big) 
= \partial_s \Big(- \frac{\partial_s \vert \phi_t' \vert}{2} {\bf t}\Big) 
= - \frac{\partial_s^2 \vert \phi_t' \vert}{2} {\bf t} 
- \frac{\partial_s \vert \phi_t' \vert }{2} \partial_s {\bf t} 
= - \frac{\partial_s^2 \vert \phi_t' \vert}{2} {\bf t} 
+ \frac{\partial_s \vert \phi_t' \vert}{2} \kappa\, {\bf n}
\end{equation}
and
\begin{equation}
\label{eq:dts}
\frac{d}{dt} (\partial_s {\bf n})(z_t) = \frac{d}{dt} ( \kappa(z_t) {\bf t}(z_t) ) 
= \Big( \frac{d}{dt} \kappa(z_t) \Big) {\bf t} 
+ \kappa\, \frac{\partial_s \vert \phi_t' \vert}{2} {\bf n}.
\end{equation}
In order to compute $\frac{d}{dt} \kappa(z_t)$, 
we would like to compare the two mixed derivatives above, 
i.e., we proceed compute the commutator. 
To do that, recall from the proof of Proposition~\ref{prop:change-normal-tangent} the map \(v\mapsto z(t,v)\) which parametrizes \(\Gamma_t\),
satisfying
\[
\partial_v z(t,v) =|\partial_v z(t,v)|\,{\bf t}(z(t,v)).
\]
Hence differentiation with respect to \(v\) along \(\Gamma_t\) is related to
arc-length differentiation by
\[
\partial_v=|\partial_v z(t,v)|\,\partial_s.
\]
We start from the curvature identity \(\partial_s{\bf t}=-\kappa{\bf n}\),
which in terms of the parameter \(v\) becomes
\[
\partial_v{\bf t}(z(t,v))=-|\partial_v z(t,v)|\,\kappa(z(t,v))\,{\bf n}(z(t,v)).
\]
Taking the scalar product with the outward unit normal, we obtain
\[
\kappa(z(t,v))=-\frac{\partial_v{\bf t}(z(t,v))\cdot{\bf n}(z(t,v))}{|\partial_v z(t,v)|}.
\]

We now differentiate the quantities on the right-hand side along the flow.
By Proposition~\ref{prop:change-normal-tangent} the derivative of \({\bf t}\) along the flow satisfies
\[
\frac{d}{dt}{\bf t}(z(t,v))=(\partial_s\nu)(z(t,v))\,{\bf n}(z(t,v)),
\]
so since \(z(t,v)\) is smooth, we may differentiate with respect to \(v\) to find
\begin{multline}
\frac{d}{dt}\partial_v{\bf t}(z(t,v))=
\partial_v\big((\partial_s\nu)(z(t,v))\,{\bf n}(z(t,v))\big)
\\=
|\partial_v z(t,v)|\,(\partial_s^2\nu)(z(t,v))\,{\bf n}(z(t,v))
+|\partial_v z(t,v)|\,\kappa(z(t,v))(\partial_s\nu)(z(t,v))\,{\bf t}(z(t,v)).
\end{multline}
Consequently,
\[
\frac{d}{dt}\big(\partial_v{\bf t}(z(t,v))\cdot{\bf n}(z(t,v))\big)
=\frac{d}{dt}\partial_v{\bf t}(z(t,v))\cdot{\bf n}(z(t,v))
+\partial_v{\bf t}(z(t,v))\cdot\frac{d}{dt}{\bf n}(z(t,v)).
\]
The first term on the right-hand side equals
\[
|\partial_v z(t,v)|\,(\partial_s^2\nu)(z(t,v)),
\]
whereas, since
\[
\partial_v{\bf t}(z(t,v))=-|\partial_v z(t,v)|\,\kappa(z(t,v))\,{\bf n}(z(t,v))
\]
and
\[
\frac{d}{dt}{\bf n}(z(t,v))=-(\partial_s\nu)(z(t,v))\,{\bf t}(z(t,v)),
\]
the second term vanishes. Thus, we find that
\[
\frac{d}{dt}
\big(\partial_v{\bf t}(z(t,v))\cdot{\bf n}(z(t,v))\big)
=|\partial_v z(t,v)|\,(\partial_s^2\nu)(z(t,v)).
\]

We also have
\[
\partial_t|\partial_v z(t,v)|=|\partial_v z(t,v)|\,\kappa(z(t,v))\nu(z(t,v)).
\]
Differentiating the expression for the curvature therefore gives
\[
\frac{d}{dt}\kappa(z(t,v))
=-\frac{|\partial_v z(t,v)|\,(\partial_s^2\nu)(z(t,v))}{|\partial_v z(t,v)|}
+\frac{\partial_v{\bf t}(z(t,v))\cdot{\bf n}(z(t,v))}{|\partial_v z(t,v)|^2}
\,\partial_t|\partial_v z(t,v)|.
\]
Using that
\[
\partial_v{\bf t}(z(t,v))\cdot{\bf n}(z(t,v))
=-|\partial_v z(t,v)|\,\kappa(z(t,v))
\]
and that
\[
\partial_t|\partial_v z(t,v)|
=|\partial_v z(t,v)|\,\kappa(z(t,v))\nu(z(t,v)),
\]
we may conclude that the identity
\[
\frac{d}{dt}\kappa(z(t,v))=-(\partial_s^2\nu)(z(t,v))
-\kappa(z(t,v))^2\nu(z(t,v))
\]
holds. Since moreover
\[
\nu(z)=\frac{1}{2}|\phi_t'(z)|, \qquad z\in\Gamma_t,
\]
this yields the claimed identity
\[
\frac{d}{dt}\kappa(z(t,v))
=
-\frac{1}{2}\partial_s^2|\phi_t'(z(t,v))|
-\frac{1}{2}\kappa(z(t,v))^2|\phi_t'(z(t,v))|.
\]

It remains to differentiate \(\Lambda_t(|\phi_t'|^2)\). Let \(F_t\) be the bounded 
harmonic function in the exterior domain with boundary values
\[
F_t=|\phi_t'|^2 \qquad \text{on }\Gamma_t.
\]
Then we have that
\[
\Lambda_t\left(|\phi_t'|^2\right)
=\partial_{{\bf n}}F_t
\qquad\text{on }\Gamma_t.
\]
We first find the boundary value of \(\partial_tF_t\). The derivative of 
\(|\phi_t'|^2\) along the flow \((z_t)_t\) is given by
\[
\begin{aligned}
\frac{d}{dt}|\phi_t'(z_t)|^2
&=2|\phi_t'|
\left(-\frac12\Lambda_t\left(|\phi_t'|^2\right)-\frac12\kappa\, |\phi_t'|^2\right) \\
&=-|\phi_t'|\Lambda_t\left(|\phi_t'|^2\right)
-\kappa\,|\phi_t'|^3.
\end{aligned}
\]
By the chain rule identity \eqref{eq:chain-rule-moving-curve},
\[
\partial_tF_t\big|_{\Gamma_t}
=-|\phi_t'|\Lambda_t\left(|\phi_t'|^2\right)
-\kappa\, |\phi_t'|^3-\frac{|\phi_t'|}{2}\Lambda_t\left(|\phi_t'|^2\right)
\]
and thus
\[
\partial_tF_t\big|_{\Gamma_t}
=-\frac32|\phi_t'|\Lambda_t\left(|\phi_t'|^2\right)-\kappa\, |\phi_t'|^3.
\]
Applying the previous lemma to this \(F_t\) gives
\begin{multline}
\label{eq:deriv-DN}
\frac{d}{dt}\Lambda_t\left(|\phi_t'|^2\right)(z_t)
=
\Lambda_t\left(-\frac32|\phi_t'|\Lambda_t\left(|\phi_t'|^2\right)-\kappa\, |\phi_t'|^3\right) \\
-\frac{|\phi_t'|}{2}\partial_s^2\left(|\phi_t'|^2\right)
-\frac{\kappa\, |\phi_t'|}{2}\Lambda_t\left(|\phi_t'|^2\right)
-\frac{\partial_s|\phi_t'|}{2}\partial_s\left(|\phi_t'|^2\right).
\end{multline}
Finally,
\[
\partial_s^2\left(|\phi_t'|^2\right)
=2\left(\partial_s|\phi_t'|\right)^2
+2|\phi_t'|\partial_s^2|\phi_t'|
\]
and
\[
\partial_s\left(|\phi_t'|^2\right)
=2|\phi_t'|\partial_s|\phi_t'|.
\]
The desired formula then follows by the last two identities into \eqref{eq:deriv-DN}.
\end{proof}

We end this section with two simple averaging identities, which are responsible for 
substantial cancellations in the asymptotic formulas for the leading coefficients 
\(\gamma_{n,N}\) compared with the formulas for the \(\widehat{h}_{\tau,j}\). 
We recall the notation \(\omega_{\infty,\tau}\) for the harmonic measure with respect
to the point at infinity relative to the exterior domain 
\(\Omega_\tau=\C\setminus\overline{\mathcal{S}_\tau}\).

\begin{lem}
\label{lem:vanishing-average}
Let \(F\) be a smooth function on \(\Gamma_\tau\). Then
\[
\int_{\Gamma_\tau}
\frac{1}{|\phi_\tau'|}\Lambda_\tau F\,d\omega_{\infty,\tau}=0.
\]
Moreover,
\[
\int_{\Gamma_\tau}
\frac{1}{|\phi_\tau'|}\partial_s^2 F\,d\omega_{\infty,\tau}=0.
\]
\end{lem}

\begin{proof}
Let \(H_F\) be the bounded harmonic extension of \(F\) to \(\widehat\C\setminus S_\tau\), so that
\[
\Lambda_\tau F=\partial_{{\bf n}}H_F\big|_{\Gamma_\tau}.
\]
By applying Green's formula in the domain \(\D(0,R)\setminus \mathcal{S}_\tau\) for large \(R>0\),
we have that
\[
\int_{\Gamma_\tau}\partial_{{\bf n}}H_F\,ds
+\int_{|z|=R}\partial_{{\bf n}}H_F\,ds=0.
\]
Since \(H_F\) is bounded and harmonic in a neighborhood of infinity, 
the integral over the large circle \(|z|=R\) tends to zero as \(R\to\infty\). Hence
\[
\int_{\Gamma_\tau}\Lambda_\tau F\,ds=0.
\]
Using \(d\omega_{\infty,\tau}=|\phi_\tau'|ds/(2\pi)\), the first identity follows. 
The second identity follows from
\[
\int_{\Gamma_\tau}
\frac{1}{|\phi_\tau'|}\partial_s^2F\,d\omega_{\infty,\tau}
=\frac{1}{2\pi}\int_{\Gamma_\tau}\partial_s^2F\,ds=0.\qedhere
\]
\end{proof}

\subsection{Derivatives of \texorpdfstring{\(R_t\)}{} and 
\texorpdfstring{\(\widehat{h}_{j,t}\)}{}}

The expression \eqref{eq:L1} for \(\mathcal{A}_1\) contains higher time-derivatives
of the effective potential \(R_t(z)\) and of the dominant coefficient 
\(\widehat{h}_{0,\tau}\). In this section we 
derive explicit potential-theoretic expressions
for these, beginning with \(R_t\).
  
\begin{lem}
\label{lem:deriv-R}
We have the following identities on \(\Gamma_t\):
\[
\partial_t^2R_t=|\phi_t'|^2,
\]
\[
\partial_t^3R_t=-\frac32|\phi_t'|\Lambda_t\left(|\phi_t'|^2\right)-\kappa\, |\phi_t'|^3,
\]
and
\begin{multline}
\partial_t^4R_t=2|\phi_t'|\Lambda_t\big(\tfrac32|\phi_t'|\Lambda_t(|\phi_t'|^2)
+\kappa\, |\phi_t'|^3\big) +3|\phi_t'|^2\big(\partial_s|\phi_t'|\big)^2
+2|\phi_t'|^3\partial_s^2|\phi_t'| \\
+3\kappa\, |\phi_t'|^2\Lambda_t(|\phi_t'|^2)
+\frac34\big(\Lambda_t(|\phi_t'|^2)\big)^2
+2\kappa^2\, |\phi_t'|^4.
\end{multline}
\end{lem}

\begin{proof}
Since
\[
\partial_tR_t=-2\log|\phi_t|,
\]
and since
\[
\partial_t\log|\phi_t|\big|_{\Gamma_t}=-\frac12|\phi_t'|^2,
\]
we immediately get
\[
\partial_t^2R_t
=
|\phi_t'|^2
\qquad\text{on }\Gamma_t.
\]

By \eqref{eq:chain-rule-moving-curve}, the third time derivative is obtained by first differentiating the restriction 
\(\partial_t^2 R_t(z_t)=|\phi_t'(z_t)|^2\) in \(t\),
and then subtracting the corresponding Neumann correction:
\[
\partial_t^3 R_t
=\frac{d}{dt}|\phi_t'(z_t)|^2
-\frac{|\phi_t'|}{2}\Lambda_t\left(|\phi_t'|^2\right).
\]
Using Lemma~\ref{lem:deriv-pot-theory}, the derivative along the flow satisfies
\[
\frac{d}{dt}|\phi_t'(z_t)|^2
=-|\phi_t'|\Lambda_t\left(|\phi_t'|^2\right)-\kappa\, |\phi_t'|^3
\]
and hence
\[
\partial_t^3R_t=-\frac32|\phi_t'|\Lambda_t\left(|\phi_t'|^2\right)-\kappa\, |\phi_t'|^3
\]
as claimed.

The fourth order derivative is obtained by the same recipe:
\[
\partial_t^4R_t=\frac{d}{dt}
\Big[-\frac32|\phi_t'(z_t)|\Lambda_t\left(|\phi_t'|^2\right)(z_t)-\kappa(z_t)\, |\phi_t'(z_t)|^3\Big]
-\frac{|\phi_t'|}{2}\Lambda_t\Big(-\frac32|\phi_t'|\Lambda_t\big(|\phi_t'|^2\big)-\kappa\, |\phi_t'|^3\Big).
\]
The first term on the right-hand side can again be calculated using Lemma~\ref{lem:deriv-pot-theory}.
Specifically, we find that
\[
\begin{aligned}
\frac{d}{dt}
\Big[-\frac32|\phi_t'|\Lambda_t\big(|\phi_t'|^2\big)-\kappa\, |\phi_t'|^3\Big](z_t)
=&-\frac32|\phi_t'|\Lambda_t
\Big(-\frac32|\phi_t'|\Lambda_t\big(|\phi_t'|^2\big)-\kappa\, |\phi_t'|^3\Big) \\
&+3|\phi_t'|^2\big(\partial_s|\phi_t'|\big)^2+2|\phi_t'|^3\partial_s^2|\phi_t'| \\
&+3\kappa\,|\phi_t'|^2\Lambda_t\big(|\phi_t'|^2\big)+\frac34\big(\Lambda_t\big(|\phi_t'|^2\big)\big)^2+2\kappa^2\,|\phi_t'|^4.
\end{aligned}
\]
Adding the normal correction term gives the claimed formula.
\end{proof}

We next turn to the computation of higher 
derivatives of \(\widehat{h}_{0,\tau}\). The following formula for the 
curvature \(\kappa(z)\) will be useful. 

\begin{lem}
\label{lem:curv-neumann}
For \(z\in \Gamma_t\),
\[
\kappa(z)=|\phi_t'(z)|-\Lambda_t(\log|\phi_t'|)(z).
\]
\end{lem}

\begin{proof}
Since \(\log|\phi_t'|\) is harmonic in the exterior domain, 
the formula equivalently reads
\[ 
\kappa = \vert \phi_t' \vert - \partial_{{\bf n}} \log \vert \phi_t' \vert. 
\]
We start from formula (3.3) of \cite{BYY}, which gives that
that
\[ 
\kappa(z) = \frac{1}{\vert \psi_t'(w) \vert} \left( 1 + \re \frac{w \psi_t''(w)}{\psi_t'(w)} \right),
\]
where $\psi_t: \C\setminus\overline{\mathbb{D}} \rightarrow \calS_t^c$ is the inverse external conformal map. 
Using standard formulas for derivatives of inverses, the same identity can be rewritten as
\begin{equation}
\label{eq:ktz}
\kappa(z) = \vert \phi_t'(z) \vert \left( 1 - \re \frac{\phi_t(z) \phi_t''(z)}{(\phi_t'(z))^2} \right).
\end{equation}
Now next compute $\partial_{{\bf n}} \log \vert \phi_t' \vert$ in terms of the conformal map. 
To this end, we recall the identity \eqref{eq:normal} for the normal, and denote by $\partial$ the standard Wirtinger  derivative.
We then have
\begin{equation}
\begin{aligned}
\partial_{{\bf n}} \log \vert \phi_t'(z) \vert 
&= {\bf n} \cdot \partial \log \vert \phi_t'(z) \vert 
= \re \Big( {\bf n} \frac{\phi_t''(z)}{\phi_t'(z)} \Big) 
= \re \Big( \frac{\phi_t(z) \overline{\phi_t'(z)}}{\vert \phi_t'(z) \vert} \frac{\phi_t''(z)}{\phi_t'(z)} \Big) \\
& = \re \Big( \frac{\phi_t(z) \overline{\phi_t'(z)}}{\vert \phi_t'(z) \vert} \frac{\phi_t''(z)}{\phi_t'(z)} \frac{\phi_t'(z)}{\phi_t'(z)} \Big) =
\vert \phi_t'(z) \vert \re \frac{\phi_t(z) \phi_t''(z)}{(\phi_t'(z))^2}.
\end{aligned}
\end{equation}
Comparing this with \eqref{eq:ktz}, the claim follows.
\end{proof}

The following lemma contains the bulk of the technicalities involved in the
calculation of \(\mathcal{A}_{1,\tau}\) and thus of \(\widehat{h}_{1,\tau}\).
\begin{lem}
\label{lem:deriv-h}
On \(\Gamma_t\), we have the following identities:
\[
\partial_t\widehat h_{0,t}=
-\frac{\Lambda_t\big(|\phi_t'|^2\big)}{2|\phi_t'|}-\frac12|\phi_t'|^2,
\]
and
\begin{multline}
\partial_t^2\widehat h_{0,t}
=\frac{1}{2|\phi_t'|}
\Lambda_t\big(\tfrac32|\phi_t'|\Lambda_t(|\phi_t'|^2)+\kappa\, |\phi_t'|^3\big)
+\big(\partial_s|\phi_t'|\big)^2+\frac12|\phi_t'|\partial_s^2|\phi_t'|
-\frac{\big(\Lambda_t(|\phi_t'|^2)\big)^2}{4|\phi_t'|^2} \\
+\frac12|\phi_t'|\Lambda_t(|\phi_t'|^2)
+\frac12\kappa\, |\phi_t'|^3 + \frac{|\phi_t'|}{4}
\Lambda_t\bigg(\frac{\Lambda_t(|\phi_t'|^2)}{|\phi_t'|}+|\phi_t'|^2\bigg).
\end{multline}
\end{lem}

\begin{proof}
Since \(\Delta Q\) is assumed to be identically 1 on a neighborhood of the droplet, 
we have that
\[
\widehat h_{0,t}=\log|\phi_t'|-\frac12\log(2\pi)
\qquad\text{on }\Gamma_t.
\]
To compute the time derivative of \(\widehat h_{0,t}\), we again use the chain rule calculation \eqref{eq:chain-rule-moving-curve}:
\[
\partial_t\widehat h_{0,t}
=\frac{d}{dt}\log|\phi_t'(z_t)|-\frac{|\phi_t'|}{2}\Lambda_t\log|\phi_t'|.
\]
From the proof of Lemma~\ref{lem:deriv-R}, we recall that
\[
\frac{d}{dt}\log|\phi_t'(z_t)|=
-\frac{\Lambda_t(|\phi_t'|^2)}{2|\phi_t'|}-\frac12\kappa\, |\phi_t'|.
\]
Using that \(\Lambda_t\log|\phi_t'|=|\phi_t'|-\kappa\)
we get the first assertion,
\[
\begin{aligned}
\partial_t\widehat h_{0,t}
&=-\frac{\Lambda_t\big(|\phi_t'|^2\big)}{2|\phi_t'|}
-\frac12\kappa|\phi_t'|
-\frac{|\phi_t'|}{2}\big(|\phi_t'|-\kappa\big) \\
&=
-\frac{\Lambda_t\big(|\phi_t'|^2\big)}{2|\phi_t'|}
-\frac12|\phi_t'|^2.
\end{aligned}
\]

Following the same approach, we find that the second derivative is
\[
\begin{aligned}
\partial_t^2\widehat h_{0,t}
=\frac{d}{dt}
\bigg[-\frac{\Lambda_t\big(|\phi_t'|^2\big)}{2|\phi_t'|}-\frac12|\phi_t'|^2\bigg](z_t)
-\frac{|\phi_t'|}{2}\Lambda_t
\Big(-\frac{\Lambda_t\big(|\phi_t'|^2\big)}{2|\phi_t'|}-\frac12|\phi_t'|^2\Big).
\end{aligned}
\]
We next compute the first term on the right-hand side, that is, the 
derivative along the flow. Using the identities from Lemma~\ref{lem:deriv-pot-theory}, we gather that
\begin{multline}
\label{eq:deriv-flow-h-second}
\frac{d}{dt}
\bigg[-\frac{\Lambda_t\big(|\phi_t'|^2\big)}{2|\phi_t'|}-\frac12|\phi_t'|^2\bigg](z_t) =
\frac{1}{2|\phi_t'|}
\Lambda_t\Big(\frac32|\phi_t'|\Lambda_t\big(|\phi_t'|^2\big)+\kappa\, |\phi_t'|^3\Big) \\
+\big(\partial_s|\phi_t'|\big)^2+\frac12|\phi_t'|\partial_s^2|\phi_t'|
-\frac{\big(\Lambda_t(|\phi_t'|^2)\big)^2}{4|\phi_t'|^2} 
+\frac12|\phi_t'|\Lambda_t\big(|\phi_t'|^2\big)
+\frac12\kappa|\phi_t'|^3 .
\end{multline}
The normal correction is
\begin{equation}
\label{eq:normal-correction-h-second}
-\frac{|\phi_t'|}{2}
\Lambda_t
\bigg(-\frac{\Lambda_t(|\phi_t'|^2)}{2|\phi_t'|}-\frac12|\phi_t'|^2\bigg) 
=\frac{|\phi_t'|}{4}\Lambda_t\bigg(\frac{\Lambda_t\big(|\phi_t'|^2\big)}{|\phi_t'|}+|\phi_t'|^2\bigg),
\end{equation}
and the claimed formula for \(\partial_t^2\widehat h_{0,t}\) follows by combining
\eqref{eq:deriv-flow-h-second} and \eqref{eq:normal-correction-h-second}.
\end{proof}

\subsection{The explicit asymptotic expansion}
In this section, prove Theorem~\ref{thm:2-term-main}. 
The first step is to evaluate the expression \(\mathcal{A}_{1,\tau}\)
explicitly.

\begin{lem}
\label{lem:L1}
The expression \(\mathcal{A}_{1,\tau}\) is explicitly given by
\begin{align}
\mathcal{A}_{1,\tau}
=&\frac{1}{24}
\Big[3|\phi_\tau'|^2-\kappa^2+3\big(\partial_s\log|\phi_\tau'|\big)^2\Big]
\\ &+\frac{1}{8|\phi_\tau'|}\Lambda_\tau\big(|\phi_\tau'|^2\big)+\frac{1}{8|\phi_\tau'|}
\Lambda_\tau\bigg(\frac{\Lambda_\tau\big(|\phi_\tau'|^2\big)}{|\phi_\tau'|}
+|\phi_\tau'|^2\bigg).
\end{align}
\end{lem}

\begin{proof}
This proof is essentially a tedious bookkeeping excercise. For equations to fit better on the page,
we temporarily introduce the notation
\[
L_{\tau}=\Lambda_\tau(|\phi_\tau'|^2).
\]
From the definition \eqref{eq:L1} of \(\mathcal{A}_{1,\tau}\),
we see that it splits naturally into four terms,
\[
\mathcal{A}_{1,\tau}=I_1+I_2+I_3+I_4,
\]
where
\[
I_1=\frac{\partial_t^2\widehat h_{0,t}(z)+
\big(\partial_t\widehat h_{0,t}(z)\big)^2}
{2\partial_t^2R_t(z)},
\qquad 
I_2=-\frac{\partial_t\widehat h_{0,t}(z)\partial_t^3R_t(z)}
{2\big(\partial_t^2R_t(z)\big)^2}\bigg|_{t=\tau},
\]
\[
I_3=-\frac{\partial_t^4R_t(z)}{8\big(\partial_t^2R_t(z)\big)^2}\bigg|_{t=\tau},
\qquad 
I_4=\frac{5\big(\partial_t^3R_t(z)\big)^2}{24\big(\partial_t^2R_t(z)\big)^3}\bigg|_{t=\tau}.
\]
We will analyze each term separately, and then see what calculations
occur.

The numerator of \(I_1\) equals
\begin{multline}
\frac{1}{2|\phi_\tau'|}
\Lambda_\tau\Big(\frac32|\phi_\tau'|L_\tau+\kappa \,|\phi_\tau'|^3\Big)
+\big(\partial_s|\phi_\tau'|\big)^2
+\frac12|\phi_\tau'|\partial_s^2|\phi_\tau'|-\frac{L_\tau^2}{4|\phi_\tau'|^2}
\\ 
+\frac12|\phi_\tau'|L_\tau + \frac12\kappa \,|\phi_\tau'|^3 + \frac{|\phi_\tau'|}{4}
\Lambda_\tau\Big(\frac{L_\tau}{|\phi_\tau'|}+|\phi_\tau'|^2\Big)
+\Big(-\frac{L_\tau}{2|\phi_\tau'|}-\frac{|\phi_\tau'|^2}{2}\Big)^2
\end{multline}
and, after expanding the square in the last expression on the right-hand side,
this becomes
\begin{multline}
\frac{1}{2|\phi_\tau'|}
\Lambda_\tau
\Big(\frac32|\phi_\tau'|L_\tau+\kappa |\phi_\tau'|^3\Big)
+\big(\partial_s|\phi_\tau'|\big)^2
+\frac12|\phi_\tau'|\partial_s^2|\phi_\tau'|
\\
+|\phi_\tau'|L_\tau+\frac12\kappa |\phi_\tau'|^3+\frac14|\phi_\tau'|^4+\frac{|\phi_\tau'|}{4}
\Lambda_\tau\Big(\frac{L_\tau}{|\phi_\tau'|}+|\phi_\tau'|^2\Big).
\end{multline}
Dividing by \(2|\phi_\tau'|^2\) gives that
\begin{multline}
\label{eq:I1}
I_1=\frac{1}{4|\phi_\tau'|^3}
\Lambda_\tau
\Big(\frac32|\phi_\tau'|L_\tau+\kappa |\phi_\tau'|^3\Big)
+\frac{\big(\partial_s|\phi_\tau'|\big)^2}{2|\phi_\tau'|^2}
+\frac{\partial_s^2|\phi_\tau'|}{4|\phi_\tau'|}        
\\
+\frac{L_\tau}{2|\phi_\tau'|}+\frac{\kappa |\phi_\tau'|}{4}+\frac{|\phi_\tau'|^2}{8}
+\frac{1}{8|\phi_\tau'|}\Lambda_\tau\Big(\frac{L_\tau}{|\phi_\tau'|}+|\phi_\tau'|^2\Big).
\end{multline}

The second contribution to \(\mathcal A_{1,\tau}\) is
\[
I_2=-
\frac{1}{2|\phi_\tau'|^4}\Big(-\frac{L_\tau}{2|\phi_\tau'|}-\frac{|\phi_\tau'|^2}{2}\Big)
\Big(-\frac32|\phi_\tau'|L_\tau-\kappa |\phi_\tau'|^3\Big).
\]
The numerator is is given by
\[
\frac34L_\tau^2
+\frac12\kappa |\phi_\tau'|^2L_\tau
+\frac34|\phi_\tau'|^3L_\tau
+\frac12\kappa |\phi_\tau'|^5,
\]
and hence \(I_2\) can be written as
\begin{equation}
\label{eq:I2}
I_2 =-\frac{3L_\tau^2}{8|\phi_\tau'|^4}-\frac{\kappa L_\tau}{4|\phi_\tau'|^2}
-\frac{3L_\tau}{8|\phi_\tau'|}-\frac{\kappa |\phi_\tau'|}{4}.
\end{equation}

The third contribution is
\begin{multline}
\label{eq:I3}
I_3 
=-\frac{1}{4|\phi_\tau'|^3}
\Lambda_\tau
\Big(\frac32|\phi_\tau'|L_\tau+\kappa |\phi_\tau'|^3\Big)
\\
-\frac{3 \big(\partial_s|\phi_\tau'|\big)^2}{8|\phi_\tau'|^2}
-\frac{\partial_s^2|\phi_\tau'|}{4|\phi_\tau'|}
-\frac{3\kappa L_\tau}{8|\phi_\tau'|^2}-\frac{3L_\tau^2}{32|\phi_\tau'|^4}-\frac{\kappa^2}{4},
\end{multline}
and, finally, the fourth one is
\begin{equation}
\label{eq:I4}
I_4
=\frac{15L_\tau^2}{32|\phi_\tau'|^4}
+\frac{5\kappa L_\tau}{8|\phi_\tau'|^2}
+\frac{5\kappa^2}{24}.
\end{equation}

Adding up \eqref{eq:I1}, \eqref{eq:I2}, \eqref{eq:I3} and \eqref{eq:I4}, the terms containing
\[
\frac{1}{4|\phi_\tau'|^3}
\Lambda_\tau
\Big(\frac32|\phi_\tau'|L_\tau+\kappa |\phi_\tau'|^3\Big)
\]
cancel. Similarly, the coefficient of \(L_\tau^2/|\phi_\tau'|^4\) is
\(-\frac38-\frac3{32}+\frac{15}{32}=0\),
the coefficient of \(\kappa  L_\tau/|\phi_\tau'|^2\) is
\(-\frac14-\frac38+\frac58=0\),
and the coefficient of \(\kappa |\phi_\tau'|\) is \(\frac14-\frac14=0\).
The two terms containing \(\partial_s^2|\phi_\tau'|\) also cancel. The remaining
terms are
\[
\frac{|\phi_\tau'|^2}{8}
-\frac{\kappa^2}{4}
+\frac{5\kappa^2}{24}
+\left(\frac12-\frac38\right)
\frac{\left(\partial_s|\phi_\tau'|\right)^2}{|\phi_\tau'|^2}
+\left(\frac12-\frac38\right)\frac{L_\tau}{|\phi_\tau'|}
+\frac{1}{8|\phi_\tau'|}
\Lambda_\tau\left(\frac{L_\tau}{|\phi_\tau'|}+|\phi_\tau'|^2\right).
\]
Since
\[
\frac{\big(\partial_s|\phi_\tau'|\big)^2}{|\phi_\tau'|^2}
=\big(\partial_s\log|\phi_\tau'|\big)^2,
\]
adding everything up we get
\[
\mathcal A_{1,\tau}=
\frac1{24}\left[3|\phi_\tau'|^2-\kappa^2
+3\big(\partial_s\log|\phi_\tau'|\big)^2\right]
+\frac{1}{8}\frac{L_\tau}{|\phi_\tau'|}        
+\frac{1}{8|\phi_\tau'|}\Lambda_\tau\bigg(\frac{L_\tau}{|\phi_\tau'|}+|\phi_\tau'|^2\bigg).
\]
Finally, recalling that \(L_\tau=\Lambda_\tau(|\phi_\tau'|^2)\), we see that this matches
with the asserted formula.
\end{proof}

Despite the rather cumbersome formula for \(\mathcal{A}_{1,\tau}\),
the values of the coefficient functions \(\widehat{h}_{j,\tau}\) at infinity
turn out to admit surprisingly simple descriptions.

\begin{prop}
\label{prop:h1}
The first two coefficient functions \(\widehat{h}_{0,\tau}\) and
\(\widehat{h}_{1,\tau}\) satisfy
\[
\widehat{h}_{0,\tau}(\infty)=\log \phi_\tau'(\infty)-\frac12\log(2\pi),
\]
and
\[
\widehat h_{1,\tau}(\infty)
=-\frac1{24}\int_{\Gamma_\tau}
\Big[3|\phi_\tau'|^2-\kappa^2+3\big(\partial_s\log|\phi_\tau'|\big)^2\Big]
\,d\omega_{\infty,\tau}.
\]
\end{prop}

\begin{proof}
Under the flatness assumption \(\Delta Q\equiv 1\) for the potential, 
\eqref{eq:h0-explicit} gives that
\[
\widehat h_{0,\tau}=\log|\phi_\tau'|-\frac12\log(2\pi)
\qquad\text{on }\Gamma_\tau.
\]
The function \(\log|\phi_\tau'|\) is harmonic in the exterior domain and has value
\(\log\phi_\tau'(\infty)\) at infinity. Hence
\[
\widehat h_{0,\tau}(\infty)=\log\phi_\tau'(\infty)-\frac12\log(2\pi),
\]
as claimed.

Since \(\widehat h_{1,\tau}\) is bounded and harmonic in the exterior domain,
we have that 
\[
\widehat h_{1,\tau}(\infty)
=\int_{\Gamma_\tau}\widehat h_{1,\tau}\,d\omega_{\infty,\tau}.
\]
By \eqref{eq:h1-implicit}, for a potential \(Q\) with \(\Delta Q\equiv 1\), we have that
\[
\widehat h_{1,\tau}=-\mathcal A_{1,\tau} \qquad\text{on }\Gamma_\tau.
\]
Lemma~\ref{lem:L1} gives an explicit formula for \(\mathcal A_{1,\tau}\), which reads
\[
\mathcal{A}_{1,\tau}=\frac1{24}
\left[3|\phi_\tau'|^2-\kappa_\tau^2+3\big(\partial_s\log|\phi_\tau'|\big)^2\right] 
+\frac{1}{8|\phi_\tau'|}\Lambda_\tau \big(|\phi_\tau'|^2\big)+\frac{1}{8|\phi_\tau'|}
\Lambda_\tau\Big(\tfrac{\Lambda_\tau(|\phi_\tau'|^2)}{|\phi_\tau'|}+|\phi_\tau'|^2\Big).
\]
By Lemma~\ref{lem:vanishing-average} the last two terms vanish 
when integrated against harmonic measure, and therefore we find that
\[
\widehat{h}_{1,\tau}(\infty)=-\int_{\Gamma_\tau}\mathcal A_{1,\tau}\,d\omega_{\infty,\tau}
=-\frac1{24}\int_{\Gamma_\tau}\left[3|\phi_\tau'|^2-\kappa_\tau^2
+3\big(\partial_s\log|\phi_\tau'|\big)^2\right]\,d\omega_{\infty,\tau},
\]
and thus the proof is complete.
\end{proof}

We are now ready for the proof of this section's main result.
 
\begin{proof}[Proof of Theorem~\ref{thm:2-term-main}]
Inspecting the asymptotic formula \eqref{eq:OP-asymp},
we see that the squared leading coefficient is given by
\begin{equation*}
\log \gamma_{N,n}^2= N \re\mathcal{Q}_\tau(\infty)
+ 2n \log|\phi'_\tau(\infty)| + \frac12\log N + \widehat{h}_{0,\tau}(\infty)
+\frac1N \widehat{h}_{1,\tau}(\infty).
\end{equation*}
Since \(\re \mathcal{Q}_\tau\) is bounded and harmonic in the
exterior, its value at infinity is given by integration against
harmonic measure. Since \(\re \mathcal{Q}_\tau=Q\) on \(\Gamma_\tau\),
\[
\re\mathcal{Q}_\tau(\infty)=\int_{\Gamma_\tau} Q(z)\,d\omega_{\infty,\tau}(z).
\]
Next, Proposition~\ref{prop:h1} gives that
\[
\widehat{h}_{0,\tau}(\infty)=\log|\phi'_\tau(\infty)| - \frac12\log(2\pi)
= -\log\mathrm{Cap}(\mathcal{S}_\tau) - \frac12\log(2\pi).
\]
so adding up all the contributions up to order \(\bigO(1)\), 
using that \(\phi'_\tau(\infty)=1/\mathrm{Cap}(\mathcal{S}_\tau)\)
and \(n=\tau N\), we get that
\[
\gamma_{N,n}^2= N \int_{\Gamma_\tau}Q\,d\omega_{\tau,\infty}
-(2\tau N+1)\log\mathrm{Cap}(\mathcal{S}_\tau) + \frac12\log N -\frac12\log(2\pi) 
+\frac1N \widehat{h}_{1,\tau}(\infty).
\]
Inserting the formula for \(\widehat{h}_{1,\tau}(\infty)\), the result follows.
\end{proof}

\subsection*{Declaration of AI-use}
Sections 1 through 5 of this paper were entirely conceived and written by the authors,
and AI tools 
were only used for proofreading purposes (Claude Opus) and for literature search (Chat GPT Astra).
As mentioned in the introduction, 
some of the computations in Section~\ref{s:coeffs}
were aided by AI. 
In particular, the authors asked ChatGPT 5.6 for assistance with
the calculations in Lemmas~\ref{lem:deriv-pot-theory} and \ref{lem:deriv-R}
and to spot the necessary 
simplifications leading to the final formula for the quantity \(\mathcal{A}_{1,\tau}\) 
in Lemma~\ref{lem:L1}. 

\subsection*{Acknowledgements}
The research of the second author was supported by Odysseus Grant G0DDD23N 
from Research Foundation Flanders (FWO), by Grant No. 2022-03611 from the Swedish Research Council
(VR), and by a grant of access to OpenAl 
models through the ChatGPT for Academic Researchers program. 

\bibliography{bibtex-res-id.bib}

\noindent
\bigskip
\smallskip

\begin{minipage}[t]{0.55\textwidth}
\noindent \sc Dario Giandinoto\newline
Stockholm University, Sweden
\newline {\tt dario.giandinoto@math.su.se}
\end{minipage}
\hfill
\begin{minipage}[t]{0.45\textwidth}
\noindent \sc Aron Wennman\newline
KU Leuven, Belgium
\newline {\tt aron.wennman@kuleuven.be}
\end{minipage}
\end{document}